\documentclass[10pt,letterpaper,leqno]{amsart}
\usepackage[OT1]{fontenc}
\usepackage{amsmath,amssymb,mathtools,needspace}
\usepackage[unicode,bookmarksnumbered]{hyperref}

\numberwithin{equation}{section}

\newtheorem{theorem}{Theorem}[section]
\newtheorem{proposition}[theorem]{Proposition}
\newtheorem{corollary}[theorem]{Corollary}
\newtheorem{lemma}[theorem]{Lemma}
\theoremstyle{plain}
\newtheorem{definition}[theorem]{Definition}

\newcommand{\R}{\mathbb R}
\newcommand{\eps}{\varepsilon}
\newcommand{\HH}{\mathsf H}
\newcommand{\MI}{\mathsf I}
\newcommand{\At}{\widetilde{A}}
\DeclareMathOperator{\supp}{supp}
\DeclareMathOperator{\dist}{dist}
\DeclareMathOperator*{\esssup}{ess\,sup}
\hypersetup{
  pdfauthor={},
  pdftitle={Sharp L\unichar{8310} Fourier estimates for Frostman measures on planar curves}
}

\title[$L^6$ Fourier estimates on planar curves]{Sharp $L^6$ Fourier estimates for\\ Frostman measures on planar curves}
\date{}
\author{Yingyu Zhao}
\address{Yingyu Zhao, Qiuzhen College, Tsinghua University, Beijing, China}
\email{zhao-yy25@mails.tsinghua.edu.cn}
\author{Yunhao Zhao}
\address{Yunhao Zhao, School of Advanced Interdisciplinary Sciences, University of Chinese Academy of Sciences, Beijing, China}
\email{zhaoyunhao23@mails.ucas.ac.cn}

\begin{document}
\begin{abstract}
We prove Conjecture~1.7 of Demeter and O'Regan~\cite{DO}. Let $\mu$ be an $s$-Frostman measure on a compact regular $C^2$ plane curve $\Gamma$ of nonvanishing curvature, where $0\leqslant s\leqslant1$. For every $\eps>0$ and every ball $B_R$ of radius $R\geqslant2$,
\[
  \int_{B_R}|\widehat\mu(\xi)|^6\,d\xi \lesssim_{\eps,\Gamma} R^{\max\{2-3s,\,1-s\}+\eps}c_s(\mu)^5\|\mu\|.
\]
The power of $R$ is optimal. The proof combines refined decoupling with the planar Furstenberg theorem to estimate the conditional mutual information between time and angular refinements of wave packets. On the parabola the argument gives sharp bounds for all real moments of order $q\geqslant2$. It also gives Demeter's conjectured bounds for approximate additive energy on the parabola and the parabolic cylinder.
\end{abstract}
\maketitle

\section{Introduction}

\subsection{The sixth moment}

Let $\Gamma=\{(v,\phi(v)):-1\leqslant v\leqslant1\}$, where $\phi\in C^2([-1,1])$ and $\inf|\phi''|>0$. If $\mu$ is a finite complex Borel measure supported on $\Gamma$, we write
\[
  \widehat\mu(\xi)=\int_\Gamma e^{-2\pi i x\cdot\xi}\,d\mu(x), \quad \xi\in\R^2,\quad \|\mu\|=|\mu|(\R^2).
\]
Let $B(x,r)$ be the closed ball of radius $r$ centered at $x$, and let $B_R$ be any ball of radius $R$ in $\R^2$. We call $\mu$ $s$-Frostman if
\[
  c_s(\mu)=\sup_{x\in\R^2,\,r>0}\frac{|\mu|(B(x,r))}{r^s}<\infty .
\]

\begin{theorem}\label{thm:main}
Let $0\leqslant s\leqslant1$ and let $\mu$ be an $s$-Frostman measure on $\Gamma$. For every $R\geqslant2$ and $\eps>0$,
\begin{equation}\label{eq:main}
  \int_{B_R}|\widehat\mu(\xi)|^6\,d\xi \lesssim_{\eps,\phi} R^{\max\{2-3s,\,1-s\}+\eps} c_s(\mu)^5\|\mu\|.
\end{equation}
Given $\Gamma$ and $s$, there exist probability measures $\mu_R$ on $\Gamma$ with $\sup_R c_s(\mu_R)<\infty$ such that $\int_{B(0,R)}|\widehat{\mu_R}|^6\gtrsim_\phi R^{\max\{2-3s,1-s\}}$.
\end{theorem}

On $C^3$ graphs, \eqref{eq:main} proves Conjecture~1.7 of Demeter and O'Regan \cite{DO}. The estimate is uniform in $s\in[0,1]$. Partitioning $\mu$ among finitely many rotated graph charts and rescaling each chart gives the same estimate on any compact regular $C^2$ plane curve of nonvanishing curvature.

Motivated by a conjecture of Orponen \cite[Conjecture~1.6]{Orp}, Orponen, Puliatti and Py\"or\"al\"a \cite[Theorem~1.1]{OPP} proved that for $0\leqslant s\leqslant1$ and $0\leqslant t<\min\{3s,1+s\}$ there exists $p=p(s,t)\geqslant1$ such that every positive measure $\sigma$ on the truncated parabola with $c_s(\sigma)\leqslant1$ satisfies
\[
  \int_{B(0,R)}|\widehat\sigma(\xi)|^p\,d\xi \lesssim_{s,t} R^{2-t},\quad R\geqslant1.
\]
Orponen, Py\"or\"al\"a and Yi \cite[Theorem~1.16]{OPY} extended this estimate to $C^3$ graphs of nonvanishing curvature, allowing $p$ and the implied constant to depend also on $\phi$. Theorem~\ref{thm:main} shows that $p=6$ suffices for every such $t$, answering the sixth moment question in \cite[Question~1]{OPP} and \cite[Remark~1.18]{OPY}.

The sharp sixth moment bound for $s\geqslant2/3$ was known on the parabola \cite[Section~1.2]{OPP} and for $C^2$ graphs \cite[Corollary~1.7]{Yi}. In the range $0<s<1$, Orponen \cite[Theorem~1.1]{Orp} obtained a sixth moment bound on the parabola with exponent $2-2s-\eta(s)$ for some $\eta(s)>0$. Dasu and Demeter \cite{DD} obtained a power saving for $C^3$ curves by combining decoupling with Furstenberg set estimates.

Demeter and Wang \cite[(1.6)]{DW} proved the exponent $2-9s/4$ for $0<s\leqslant1/2$ on $C^3$ graphs of nonvanishing curvature. For $0<s\leqslant2/3$, Demeter and O'Regan \cite[Theorem~1.8]{DO} obtained $2-5s/2$ on the parabola, and O'Regan, Wu and Yi \cite[Theorem~1.7]{OWY} proved this bound for $C^3$ graphs.

\subsection{The moment bound with arc masses}

The $L^2$ estimate at radius $R$ involves the squared masses of arcs of diameter $\sim R^{-1}$. We retain this dependence at every order $q\geqslant2$. Write $\Gamma_I=\Gamma\cap(I\times\R)$ for any interval $I$. Given a partition $\mathcal I_R$ of $[-1,1]$ into intervals of length $\sim R^{-1}$ with fixed comparison constants, let
\[
  \Sigma_R(\mu)=\sum_{I\in\mathcal I_R}|\mu|(\Gamma_I)^2.
\]

\begin{theorem}\label{thm:moments}
Let $0\leqslant s\leqslant1$ and $2\leqslant q<\infty$. For every $s$-Frostman measure $\mu$ on $\Gamma$, $R\geqslant2$ and $\eps>0$,
\begin{equation}\label{eq:moments}
  \int_{B_R}|\widehat\mu(\xi)|^q\,d\xi \lesssim_{\eps,q,\phi} R^{2-\min\{(q-2)s/2,\,2s,\,1\}+\eps}c_s(\mu)^{q-2}\Sigma_R(\mu).
\end{equation}
\end{theorem}

The Frostman condition on each arc gives
\[
  \Sigma_R(\mu)\leqslant\max_{I\in\mathcal I_R}|\mu|(\Gamma_I)\,\|\mu\| \lesssim_\phi R^{-s}c_s(\mu)\|\mu\|.
\]
Thus \eqref{eq:moments} gives \eqref{eq:main} at $q=6$ and, for general $q$, yields the exponent
\begin{equation}\label{eq:powers}
  \max\{2-qs/2,\,2-3s,\,1-s\}
\end{equation}
up to the loss $R^\eps$. Section~\ref{sec:consequences} shows that \eqref{eq:powers} is sharp on every such graph for $q\leqslant6$ or $s\geqslant1/2$ and on the parabola for all $q,s$. In the latter case the sixth moment lower bound gains a factor $\log R$ for $0<s\leqslant1/2$, so the loss $R^\eps$ cannot in general be replaced by a constant.

\subsection{Triple sums and additive energy}

Write $\mu^{*3}=\mu*\mu*\mu$. The identity
\[
  |\widehat{\mu^{*3}}(\xi)|^2=|\widehat\mu(\xi)|^6
\]
relates \eqref{eq:main} to the Riesz energy of $\mu^{*3}$. For a finite positive measure $\sigma$ on $\R^2$ let
\[
  I_t(\sigma)=\iint\frac{d\sigma(x)\,d\sigma(y)}{|x-y|^t},\quad 0<t<2.
\]

\needspace{7\baselineskip}
\begin{corollary}\label{cor:sum}
Let $0\leqslant s\leqslant1$.
\begin{enumerate}
\item\label{it:energy} Every positive $s$-Frostman measure $\mu$ on $\Gamma$ satisfies
\[
  I_t(\mu^{*3})<\infty,\quad 0<t<\min\{3s,1+s\}.
\]
\item\label{it:dimension} Every Borel set $E\subset\Gamma$ of Hausdorff dimension $s$ satisfies
\[
  \dim_{\mathrm H}(E+E+E)\geqslant\min\{3s,1+s\}.
\]
\end{enumerate}
\end{corollary}

On the parabola these are the energy and dimension bounds proposed in \cite[Question~1]{OPP}. The earlier dimension bound for three summands was $\min\{5s/2,1+s\}$ \cite[Theorem~1.3]{OPP}. Orponen and Shmerkin \cite[Theorem~6.9]{OS} proved equality with $3s$ for $s$-Ahlfors regular sets with $0<s\leqslant1/2$.

Suppose that a finite set $P\subset\Gamma$ or $P\subset\Gamma\times[0,1]$ satisfies the counting hypothesis of Corollary~\ref{cor:energy} with $\delta=R^{-1}$ and fixed $C$. Then the factor $\Sigma_R(\mu)$ in \eqref{eq:moments} yields a bound linear in $\#P$ for the number of pairs of triples whose sums differ by $O(R^{-1})$.

\subsection{Outline of the proof}

When $s>0$, interpolation reduces Theorem~\ref{thm:moments} to the critical order $q=\min\{6,2+2/s\}$. On a lattice box $S$ we expand $F(x,t)=\widehat\mu(-x,-t)$ along paths of wave packets as in Section~\ref{sec:packets}. At level $a\in[0,1]$ the angular and time intervals determine the transverse width through
\[
  |\theta_a|\sim R^{-a},\quad |S_{2a}|\sim R^{2a},\quad |S_{2a}|\,|\theta_a|\sim R^a .
\]

A wave packet can have many predecessors concentrated at a single time. To measure the spread of these times, we apply the two estimates of Section~\ref{sec:matrix} to a common family of paths selected in Section~\ref{sec:paths}. The local sixth moment controls the average number of predecessors per wave packet, even when $q<6$. The second moment on a time slice controls how many can occur at any one time.

For each $R$ and each grid of scales, we use a single probability measure on the selected paths to compare conditional entropies across levels. Let $\Pi_a$ be the vertex at level $a$ of a path sampled from this measure. Since $\Pi_a$ specifies $S_{2a}$, the chain rule for the limiting entropies gives, for $0\leqslant a<b\leqslant1$,
\[
  \HH(S_{2a}\mid\Pi_b)=\HH(\Pi_a\mid\Pi_b)-\HH(\Pi_a\mid\Pi_b,S_{2a}).
\]
Proposition~\ref{prop:time} uses the two counts to bound this difference from below and relates the critical moment to time entropy and the initial amplitude.

Over a time interval of length $\sim R^{h+k}$, angular uncertainty $R^{-h}$ gives transverse uncertainty $\sim R^k$. In \eqref{eq:maxima} we express the angular and time contributions as maxima $\mathcal D(\alpha)$ and $\mathcal R(\alpha)$ of affine functions with slopes $h+k$ and $2y$. Fix $0<\alpha<\min\{s,1/2\}$ and choose a maximizing pair $(h,k)$ with $k$ largest. Proposition~\ref{prop:comparison} gives $y\leqslant h+k$ for every maximizing time scale $y$. Integrating the resulting derivative inequality gives
\[
  \mathcal R(\alpha)-\mathcal R(0)\leqslant2\big(\mathcal D(\alpha)-\mathcal D(0)\big),
  \quad 0\leqslant\alpha\leqslant\min\{s,1/2\},
\]
which implies the moment bound.

To prove the proposition, suppose $y>h+k$. Shortening the time interval and refining the direction of the line through $\Pi_0$ give two refinements of equal transverse width. Sections~\ref{sec:projection} and~\ref{sec:addition} use the planar Furstenberg theorem and a functional form of Macbeath's addition theorem to bound the conditional mutual information of the two refinements from below. In Section~\ref{sec:comparison} we combine this bound with the fixed-time estimate and the angular entropy bound to contradict the choice of maximizing scales.

\subsection{Notation}

The symbols $\#E$ and $|E|$ denote the cardinality and Lebesgue measure of a set $E$, respectively. We write $A\lesssim B$ if $A\leqslant CB$ for a constant $C$ independent of the scale, and $A\sim B$ if both $A\lesssim B$ and $B\lesssim A$. Subscripts indicate dependence of the constant. We use $v_+=\max\{v,0\}$ and $\log_R x=\log x/\log R$, where $\log$ is the natural logarithm.

In the proof, implicit constants may depend on $s,q,\phi$ and the comparison constants for $\mathcal I_R$. On the grid of mesh $1/m$ they may also depend on $m$. We first let $R\to\infty$ with $m$ fixed, then let $m\to\infty$. Grid cells are half-open, with outer endpoints included as needed. Derivatives used as measurable functions are assigned the value zero at points of nondifferentiability.

\section{Wave packet decomposition}\label{sec:packets}

\subsection{Reduction to the critical moment}

Fix $s$ and let $\nu=(\pi_1)_\#\mu$, where $\pi_1(x,t)=x$. Then
\[
  F(x,t)=\widehat\mu(-x,-t) =\int e^{2\pi i(x\xi+t\phi(\xi))}\,d\nu(\xi).
\]
The projection is bi-Lipschitz on $\Gamma$, so $|\nu|(I)=|\mu|(\Gamma_I)$ and $\sup_I |I|^{-s}|\nu|(I)\sim c_s(\mu)$, where $I$ ranges over bounded intervals of positive length. If $\nu\ne0$, we normalize to $\sup_I|I|^{-s}|\nu|(I)=1$, so $\|F\|_\infty\leqslant\|\nu\|\lesssim1$.

Let $\mathcal I_R$ be the dyadic partition with $(4R)^{-1}\leqslant|I|<(2R)^{-1}$ and write $\Sigma_R=\sum_{I\in\mathcal I_R}|\nu|(I)^2$. For any other partition $\mathcal J_R$ into intervals of length $\sim R^{-1}$, Cauchy--Schwarz and bounded overlap give
\[
  \sum_{J\in\mathcal J_R}|\nu|(J)^2
  \lesssim\sum_{J\in\mathcal J_R}\sum_{I\in\mathcal I_R,\,I\cap J\ne\varnothing}|\nu|(I)^2
  \lesssim\Sigma_R .
\]
Interchanging the partitions gives the reverse bound.

Order the intervals $I_j\in\mathcal I_R$ from left to right. Write $B_R=B(z,R)$ and use the majorant $\chi((\,\cdot-z)/R)$ with $\chi\in\mathcal S(\R^2)$ and $\chi\geqslant\mathbf1_{B(0,1)}$. Expanding the square gives
\[
  \int_{B_R}|F|^2 \lesssim R^2\sum_{j,k}\frac{|\nu|(I_j)|\nu|(I_k)}{(1+|j-k|)^2} \lesssim R^2\Sigma_R ,
\]
since $1+R|\xi-\xi'|\gtrsim1+|j-k|$ on $I_j\times I_k$ and $\sum_{n\in\mathbb Z}(1+|n|)^{-2}<\infty$.

The $L^\infty$ bound now suffices when $s=0$. Assume $s>0$ and write $p$ for the desired moment order. The gain $\min\{(p-2)s/2,2s,1\}$ in \eqref{eq:moments} first reaches its maximum at the critical order
\[
  q=\min\{6,2+2/s\},\quad \tfrac12(q-2)s=\min\{2s,1\}.
\]
H\"older's inequality gives, for $2<p<q$,
\[
  \int_{B_R}|F|^p\leqslant \left(\int_{B_R}|F|^2\right)^{(q-p)/(q-2)} \left(\int_{B_R}|F|^q\right)^{(p-2)/(q-2)}.
\]
Thus the gain at $p$ is $\frac{p-2}{q-2}\min\{2s,1\}=(p-2)s/2$. If $p>q$, the bound $|F|^p\leqslant\|F\|_\infty^{p-q}|F|^q$ preserves the gain at $q$.

Since the partition respects the split at zero, the triangle inequality reduces the proof to $[-1,0)$ or $[0,1]$. Then $\|\nu\|\leqslant1$. A translation of $F$ by $h=(h_1,h_2)$ replaces $d\nu(\xi)$ by $e^{2\pi i(h_1\xi+h_2\phi(\xi))}\,d\nu(\xi)$, preserving $|\nu|$. We may center $B_R$ at $(0,R)$. With $S=\mathbb Z^2\cap([-2R,2R]\times[0,2R])$ we have
\[
  \int_{B_R}|F|^q\leqslant \int_{[0,1)^2}\sum_{(x,t)\in S}|F(x+h_1,t+h_2)|^q\,dh.
\]
By the same translation argument it suffices to prove
\begin{equation}\label{eq:target}
  \|F\|_{\ell^q(S)}^q\lesssim_\eps R^{2-\min\{2s,1\}+\eps}\Sigma_R .
\end{equation}

Suppose \eqref{eq:target} fails for some $\eps>0$. Along a sequence $R\to\infty$, with $\nu$ depending on $R$, we then have
\[
  R^{2-\min\{2s,1\}+\eps}\leqslant\frac{\|F\|_{\ell^q(S)}^q}{\Sigma_R}
  \lesssim R^3\|\nu\|^{q-2}\leqslant R^3 .
\]
Here the upper bound follows from $\#S\lesssim R^2$, $|F|\leqslant\|\nu\|\leqslant1$ and $\|\nu\|^2\leqslant(\#\mathcal I_R)\Sigma_R\lesssim R\Sigma_R$. Passing to a subsequence before choosing the scales, we may assume that
\begin{equation}\label{eq:failure}
  \lim_{R\to\infty}\log_R\frac{\|F\|_{\ell^q(S)}^q}{\Sigma_R} >2-\min\{2s,1\}.
\end{equation}
In particular, the ratio exceeds $R$ for large $R$, so $\|\nu\|^{q-2}\gtrsim R^{-2}$. Since $q\geqslant4$,
\[
  \|F\|_{\ell^q(S)}^q\geqslant R\Sigma_R\gtrsim\|\nu\|^2\gtrsim R^{-2}.
\]
We use the resulting lower bound $\|F\|_{\ell^q(S)}\gtrsim R^{-2/q}\geqslant R^{-1/2}$ to absorb truncation errors.

\subsection{Time intervals and directions}

Let $m\geqslant2$ be a power of two. For $a\in[0,1]\cap m^{-1}\mathbb Z$, let
\[
  L_a=\begin{cases}
    1,&a=0,\\
    2^{\lfloor a\log_2 R\rfloor+2},&a>0.
  \end{cases}
\]
Let $\theta_a$ range over the dyadic subintervals of length $L_a^{-1}$ of the fixed unit interval, with centers $\xi_a$. In particular $\theta_1$ ranges over $\mathcal I_R$ on this interval. The cap over $\theta_a$ has dimensions $L_a^{-1}\times L_a^{-2}$, so we use wave packets of width $L_a$ on time intervals of length $L_a^2$. Let $t_a=t_a(t)=L_a^2\lfloor t/L_a^2\rfloor$ for $t\in[0,2R]\cap\mathbb Z$. Then $t_0=t$ and $t_a=0$ for $a\geqslant1/2$.

Sums and products indexed by $a<b$ run over consecutive levels $b=a+1/m$. Let $K=L_b/L_a\sim R^{1/m}$. The intervals $[t_a,t_a+L_a^2)$ are nested since $L_b/L_a$ is a power of two. Thus $t_b=L_b^2\lfloor t_a/L_b^2\rfloor$, so
\[
  0\leqslant t_a-t_b<L_b^2,\quad \sum_{a<b}(t_a-t_b)=t .
\]

\begin{definition}[Vertices and compatibility]\label{def:vertices}
At level $a>0$ the \emph{vertices} are the triples $(\theta_a,t_a,x_a)$ with $t_a\in L_a^2\mathbb Z\cap[0,2R]$ and $x_a\in(L_a/16)\mathbb Z$. At level zero they are the points $(x,t)\in S$, with $x_0=x$ and $\theta_0$ the fixed unit interval. Vertices at consecutive levels $a<b$ are \emph{compatible} if
\[
  \theta_b\subset\theta_a,\quad [t_a,t_a+L_a^2)\subset[t_b,t_b+L_b^2).
\]
\end{definition}

To keep the phase error bounded for $0\leqslant t_a-t_b<L_b^2$, we take the tangent on $\theta_b$. We write, for $\xi\in\theta_b$,
\[
  P_b(\xi)=\phi(\xi_b)+\phi'(\xi_b)(\xi-\xi_b),\quad \rho_b(\xi)=C^{-1}L_b^2(\phi(\xi)-P_b(\xi)),
\]
extending $P_b$ affinely to $\R$. Taylor's formula gives $|\rho_b|\leqslant1$ for a fixed large $C$. To separate the time variables from $\xi$, expand only the remainder $e^{2\pi i(t_a-t_b)(\phi(\xi)-P_b(\xi))}$ at each step. For $\xi\in\theta_1$ and its ancestors $\theta_b$ this gives, with $\mathbf j=(j_a)_{a<1}$,
\begin{equation}\label{eq:phase}
  e^{2\pi i t\phi(\xi)}=\prod_{a<b} e^{2\pi i (t_a-t_b)P_b(\xi)} \sum_{\mathbf j\in\mathbb N_0^m} \prod_{a<b}\frac{(2\pi i C)^{j_a}}{j_a!} \left(\frac{t_a-t_b}{L_b^2}\right)^{j_a}\rho_b(\xi)^{j_a}.
\end{equation}
The series converges absolutely since $|\rho_b|\leqslant1$ and $0\leqslant (t_a-t_b)/L_b^2<1$. We absorb the remainders into the terminal measure
\[
  d\nu_{\mathbf j}=\Big(\prod_{a<b}\rho_b^{j_a}\Big)\,d\nu, \quad |\nu_{\mathbf j}|\leqslant|\nu|.
\]

\subsection{Matrices between consecutive levels}

Fix $\psi\in C_c^\infty((-8,8))$ equal to one on $[-2,2]$. To each vertex $U$ at level $a>0$ associate the function
\[
  \varphi_U(\xi)=L_a^{1/2}\psi(L_a(\xi-\xi_a))e^{-2\pi i x_a(\xi-\xi_a)} .
\]
With $\mathbf j$ and $\theta_1$ fixed, expand $\nu_{\mathbf j}|_{\theta_1}$ in Fourier series on the interval of length $16/L_1$ centered at $\xi_1$. Multiplication by $\psi(L_1(\xi-\xi_1))$ gives, in distributions,
\[
  \nu_{\mathbf j}|_{\theta_1}=\sum_{x_1\in L_1\mathbb Z/16}c_{T,\,\mathbf j}\varphi_T, \quad c_{T,\,\mathbf j}=\frac{L_1^{1/2}}{16}\int_{\theta_1} e^{2\pi i x_1(\xi-\xi_1)}\,d\nu_{\mathbf j}(\xi),
\]
where $T=(\theta_1,0,x_1)$. In particular, $|c_{T,\,\mathbf j}|\leqslant L_1^{1/2}|\nu|(\theta_1)/16$.

To expand a wave packet at level $b$ in the preceding family, let $U,T$ be compatible vertices at $a>0$ and $b$, respectively. We use the tangent of the column $T$ throughout the integral
\begin{equation}\label{eq:matrix}
  M_{ab}(U,T)=\frac{L_a^{1/2}}{16}\int e^{2\pi i[x_a(\xi-\xi_a)+(t_a-t_b)P_b(\xi)]}\varphi_T(\xi)\,d\xi .
\end{equation}
At $a=0$ the entry is $\int e^{2\pi i[x\xi+(t-t_b)P_b(\xi)]}\varphi_T(\xi)\,d\xi$. Incompatible entries vanish. On $\supp\varphi_T$ we have $L_a|\xi-\xi_a|\leqslant1/2+8/K<2$ for large $R$. Hence for each compatible pair of time and angular intervals with $a>0$, Fourier inversion at level $a$ gives
\[
  e^{2\pi i (t_a-t_b)P_b(\xi)}\varphi_T(\xi) =\sum_{x_a\in(L_a/16)\mathbb Z}M_{ab}(U,T)\varphi_U(\xi).
\]
Once $(x,t)$ and $\theta_1$ are fixed, compatibility determines all intermediate times and angular intervals. We can thus test the terminal Fourier series against $e^{2\pi i x\xi}$ times the product of tangent exponentials in \eqref{eq:phase}, inserting a smooth compactly supported cutoff equal to one on all wave packet supports.

To justify the summation and locate the relevant vertices, observe that the phase in \eqref{eq:matrix} is affine with slope $x_a-x_b+(t_a-t_b)\phi'(\xi_b)$, so the change of variable to $L_b(\xi-\xi_b)$ and the decay of $\widehat\psi$ give, also at $a=0$,
\begin{equation}\label{eq:envelope}
  |M_{ab}(U,T)|\lesssim_D K^{-1/2} \left(1+\frac{|x_a-x_b+(t_a-t_b)\phi'(\xi_b)|}{L_b}\right)^{-D}.
\end{equation}
The spacing of $x_b/L_b$ is $1/16$ for fixed $U,\theta_b$, so $\sum_{x_b}|M_{ab}(U,T)|\lesssim K^{-1/2}$. Iterating and using the estimate for $c_{T,\mathbf j}$, we bound the absolute sum at each $(x,t)$ by
\[
  C_m\sum_{\theta_1}L_1^{1/2}|\nu|(\theta_1) \prod_{a<b}(L_a/L_b)^{1/2} =C_m\|\nu\|.
\]
This bound includes the sum over $\mathbf j$ since $\sum_{j_a\geqslant0}(2\pi C)^{j_a}/j_a!<\infty$ and $m$ is fixed.

\begin{definition}[Edges and paths]\label{def:edges}
For $\eta>0$, two vertices at consecutive levels $a<b$ are \emph{adjacent} if and only if they are compatible and
\begin{equation}\label{eq:edge}
  |x_a-x_b+(t_a-t_b)\phi'(\xi_b)|\leqslant R^\eta L_b .
\end{equation}
On such an \emph{edge} we call the vertex at level $a$ a \emph{predecessor} of the vertex at level $b$. A \emph{path} is a sequence of vertices at successive levels with adjacent consecutive terms.
\end{definition}

Keeping $U,\theta_b$ fixed, we sum \eqref{eq:envelope} with exponent $D+1$ over the discarded entries to obtain, for $D>0$,
\[
  \sum_{x_b:\,U,T\text{ not adjacent}}|M_{ab}(U,T)|
  \lesssim_D K^{-1/2}\int_{R^\eta}^\infty (1+u)^{-D-1}\,du
  \lesssim_D K^{-1/2}R^{-\eta D}.
\]
Using this bound at one discarded step in the preceding summation gives a total error $O_{m,D}(R^{-\eta D})$. We take $\eta=\eta_R\to 0^+$ sufficiently slowly that this error is $O(R^{-3})$, as in Proposition~\ref{prop:tests}. We retain the notation $M_{ab}$ for the matrices restricted to edges.

Along a path from $(x,t)$, compare the two consecutive axes at time $t$. Since $0\leqslant t-t_a<L_a^2$ and the slopes differ by $O(L_a^{-1})$, \eqref{eq:edge} gives
\[
  \big|x_a-x_b+(t-t_b)\phi'(\xi_b)-(t-t_a)\phi'(\xi_a)\big| \leqslant R^\eta L_b+O(L_a).
\]
The position differences telescope. Starting from $(x_0,t_0)=(x,t)$ and summing up to level $a$, we obtain
\begin{equation}\label{eq:axis}
  |x-x_a+(t-t_a)\phi'(\xi_a)|\lesssim_m R^\eta L_a\sim R^{a+\eta} .
\end{equation}
We retain only vertices reachable from $S$. By \eqref{eq:axis}, $|x_a|\lesssim_m R^{1+\eta}$, so the number of reachable vertices in Definition~\ref{def:vertices} is polynomially bounded in $R$ for $0<\eta\leqslant1$. At level one, $t_1=0$ and the spacing $L_1/16\sim R$ leave $O_m(R^\eta)$ positions per direction.

\subsection{Selection of the terminal intervals}

Combining \eqref{eq:phase} with the successive Fourier expansions gives the wave packet decomposition at each $(x,t)\in S$,
\[
  F(x,t)= \sum_{\mathbf j\in\mathbb N_0^m} \sum_{(U_a),\,U_0=(x,t)}c_{U_1,\mathbf j} \prod_{a<b}\left[ \frac{\big(2\pi i C(t_a-t_b)/L_b^2\big)^{j_a}}{j_a!} M_{ab}(U_a,U_b)\right]+O(R^{-3}).
\]
The inner sum runs over paths from $(x,t)$ to level one, with $t_a$ the time of $U_a$.

The terminal masses control both $c_{T,\mathbf j}$ and the number of directions inside $\theta_a$. By the absolute sum bound following \eqref{eq:envelope}, discarding intervals of mass below $R^{-4}$ costs $O_m(L_1R^{-4})=O_m(R^{-3})$ per point. Group the remaining intervals into $O(\log R)$ dyadic classes
\[
  R^{-\omega_R}\leqslant|\nu|(\theta_1)<2R^{-\omega_R},\quad R^{-\omega_R}\in 2^{\mathbb Z}.
\]

Fix one class and $\mathbf j$. Since $t_a$ determines $t_b$, the time factor at each step depends only on the row. For each row $U$ at level $a<1$ and each terminal vertex $T$ in the class let
\[
  C_a(U,U)=\left(\frac{t_a-t_b}{L_b^2}\right)^{j_a}, \quad C_1(T,T)=R^{\omega_R-1/2}c_{T,\,\mathbf j}
\]
with $C_1$ zero off the class. These diagonal matrices are contractions since $0\leqslant t_a-t_b<L_b^2$ and $|c_{T,\mathbf j}|\leqslant \tfrac18L_1^{1/2}R^{-\omega_R}\leqslant R^{1/2-\omega_R}$. The two truncations contribute at most $O_m(R^{2/q-3})$ in $\ell^q(S)$, less than $\|F\|_{\ell^q(S)}/2$ for large $R$. The triangle inequality over the mass classes and absolute summability in \eqref{eq:phase} give a class for which
\begin{equation}\label{eq:product}
  \|F\|_{\ell^q(S)}\lesssim_m (\log R)
  \sup_{(C_a)}
  \Big\|\Big(\prod_{a<b}C_aM_{ab}\Big)
  C_1(R^{1/2-\omega_R}\mathbf1)\Big\|_{\ell^q(S)}.
\end{equation}
The supremum is over diagonal contractions $C_a$, with $C_1$ supported on the selected class. Since $R^{-4}/2\leqslant R^{-\omega_R} \leqslant L_1^{-s}$, we have $s\leqslant\omega_R\leqslant5$ for large $R$.

The selected intervals $\theta_1\subset\theta_a$ are disjoint and each has mass at least $R^{-\omega_R}$. The Frostman bound therefore gives
\begin{equation}\label{eq:descendants}
  \#\{\theta_1\subset\theta_a:\theta_1\text{ is selected}\} \leqslant R^{\omega_R}|\nu|(\theta_a)\lesssim R^{\omega_R-sa}.
\end{equation}

\section{Estimates for the sampling matrices}\label{sec:matrix}

Restrict a factor $M_{ab}$ in \eqref{eq:product} to rows $\mathcal U$ and columns $\mathcal T$. To count large entries of $M_{ab}\mathbf v$ we estimate the sixth moment over $\mathcal U$ and the second moment on a time slice. Let $\mathcal U(T_0)$ denote the neighbors of $T_0$ in $\mathcal U$ and $t_a(U)$ the time of $U$.

\begin{proposition}\label{prop:tests}
Fix $m$. Given $\eta>0$, let $\mathcal U,\mathcal T$ be sets of reachable vertices at consecutive levels $a<b$, respectively. Let $B\geqslant1$ bound the number of neighbors in $\mathcal T$ of each $U\in\mathcal U$. Let $\mathbf v$ be supported on $\mathcal T$ with $\|\mathbf v\|_\infty\leqslant1$. Then there exists a sequence $\eta_R\to 0^+$ such that, with $\eta=\eta_R$, the truncation error in Section~\ref{sec:packets} is $O(R^{-3})$ and the following estimates hold for every $\eps>0$.
\begin{enumerate}
\item\label{it:sixth} The sixth moment over $\mathcal U$ satisfies
\begin{equation}\label{eq:tests}
  \sum_{U\in\mathcal U}|(M_{ab}\mathbf v)_U|^6\lesssim_{\eps,m} R^\eps B^2\#\mathcal T.
\end{equation}
\item\label{it:slice} For every $T_0\in\mathcal T$ and $t_*\in L_a^2\mathbb Z$, we have
\[
  \sum_{U\in\mathcal U(T_0),\,t_a(U)=t_*} |(M_{ab}\mathbf v)_U|^2\lesssim_{\eps,m} R^\eps B .
\]
\end{enumerate}
\end{proposition}

\subsection{Rescaling and refined decoupling}

Compatibility amounts to agreement on $(t_b,\theta_a)$, since $t_a$ fixes $t_b$ and $\theta_b$ fixes $\theta_a$. Thus $M_{ab}$ splits into disjoint blocks $\mathcal U'\times\mathcal T'$. On each block we rescale the cap over $\theta_a$ to unit size.

Extend $\phi$ by its endpoint quadratics. Given $\xi_0\in[-1,1]$ and $0<r\leqslant1$, write
\[
  \phi_{\xi_0,r}(v)= \frac{\phi(\xi_0+rv)-\phi(\xi_0)-rv\phi'(\xi_0)}{r^2}.
\]
Since $\phi_{\xi_0,r}''(v)=\phi''(\xi_0+rv)$, rescaling the extension preserves the curvature bounds and a modulus of continuity $\Omega$ for the second derivative. The curve $\gamma=\phi_{\xi_a,1/L_a}$ satisfies $\|\gamma\|_{C^2([-1/2,1/2])}\lesssim1$ and $|\gamma''|\sim1$. Constants may depend on these bounds and $\Omega$.

\begin{definition}[Wave packets for tangent segments]\label{def:packets}
Let $K\geqslant2$ and $u_T\in\R$. Write $\ell_T(v)=\gamma(\xi_T)+\gamma'(\xi_T)(v-\xi_T)$ for $\xi_T\in[-1/2,1/2]$. With $\psi$ as in Section~\ref{sec:packets}, the \emph{wave packet} of width $K$ associated to $(\xi_T,u_T)$ is
\begin{equation}\label{eq:packets}
  G_T(u,\tau)=K^{1/2}\int e^{2\pi i[uv+\tau\ell_T(v)-u_T(v-\xi_T)]} \psi(K(v-\xi_T))\,dv .
\end{equation}
A family with common $K$ and $\gamma$ must satisfy $\#\{T:(\xi_T,u_T)\in I\times J\}\lesssim1$ for all intervals $I,J$ of lengths $K^{-1},K$, respectively.
\end{definition}

In \eqref{eq:matrix} let $\xi=\xi_a+v/L_a$. Each $T\in\mathcal T'$ has rescaled coordinates $\xi_T=L_a(\xi_b-\xi_a)\in[-1/2,1/2]$ and $u_T=x_b/L_a$. The corresponding coordinates for $U\in\mathcal U'$ are
\[
  (u,\tau)=\left(\frac{x_a+(t_a-t_b)\phi'(\xi_a)}{L_a}, \frac{t_a-t_b}{L_a^2}\right).
\]
In these coordinates the tangent at $\xi_b$ satisfies
\[
  P_b(\xi_a+v/L_a)=\phi(\xi_a)+\frac{v}{L_a}\phi'(\xi_a) +\frac{\ell_T(v)}{L_a^2}.
\]
Thus by \eqref{eq:matrix} and its analogue at $a=0$, the entry before truncation is
\[
  e^{2\pi i(t_a-t_b)\phi(\xi_a)}G_T(u,\tau)
  \begin{cases}
    1/16,&a>0,\\
    e^{2\pi i x\xi_0},&a=0.
  \end{cases}
\]
The factor multiplying $G_T$ is constant along each row. The coordinates $\xi_T,u_T$ lie on grids of spacings $K^{-1},K/16$, so the multiplicity condition in Definition~\ref{def:packets} holds. The sample times $\tau$ lie in $\mathbb Z\cap[0,K^2)$. At fixed $\tau$ the $u$-coordinates lie on a translate of $\tfrac{1}{16}\mathbb Z$ for $a>0$ and of $\mathbb Z$ for $a=0$. Moreover,
\[
  u-u_T+\tau\gamma'(\xi_T) =\frac{x_a-x_b+(t_a-t_b)\phi'(\xi_b)}{L_a},
\]
so \eqref{eq:edge} is precisely the bound $|u-u_T+\tau\gamma'(\xi_T)|\leqslant R^\eta K$.

The normalization in \eqref{eq:packets} gives $\|G_T(\cdot,\tau)\|_{L^2(\R)}=\|\psi\|_2$ for each $\tau$ by Plancherel. Changing variables to $K(v-\xi_T)$ gives, for every $D>0$,
\begin{align*}
  |G_T(u,\tau)| &=K^{-1/2}\left|\widehat\psi\left( \frac{u_T-u-\tau\gamma'(\xi_T)}K\right)\right|\\
  &\lesssim_D K^{-1/2} \left(1+\frac{|u-u_T+\tau\gamma'(\xi_T)|}K\right)^{-D}.
\end{align*}
Thus the contribution of $G_T$ to a square of side $K$ decays with the distance from the square to the axis $u=u_T-\tau\gamma'(\xi_T)$. The next lemma bounds the sixth moment in terms of the number of nearby axes.

\begin{lemma}\label{lem:refined}
Let $0<\eps\leqslant1$ and $M\geqslant1$. Let $\{G_T:T\in\mathcal T\}$ be as in Definition~\ref{def:packets} and let $\mathcal P$ be a family of grid squares of side $K$ in $|\tau|\lesssim K^2$. Suppose $\#\mathcal T+\#\mathcal P\leqslant K^C$ for a fixed $C$ and that the center $(u_P,\tau_P)$ of each $P\in\mathcal P$ satisfies
\[
  \#\{T\in\mathcal T:|u_P-u_T+\tau_P\gamma'(\xi_T)|\leqslant K^{1+\eps}\}\leqslant M.
\]
Then for $|v_T|\leqslant1$,
\[
  \int_{\bigcup_{P\in\mathcal P}P} \Big|\sum_{T\in\mathcal T}v_TG_T\Big|^6 \lesssim_{\eps,C} K^\eps M^2\#\mathcal T .
\]
\end{lemma}

\begin{proof}
We adapt the refined decoupling argument of Guth, Iosevich, Ou and Wang \cite[Theorem~4.2]{GIOW}. Parabolic rescaling preserves the sixth moment of each frequency piece. To sum over the pieces we weight each integral by the inverse square of the local multiplicity, compensating for H\"older's inequality after decoupling.

Choose a small dyadic $r$ depending on $\eps$ and the bounds for $\gamma$. At step $j$ the width is $H=r^jK$. Stop at the first $j_*$ with $H\leqslant K^{\eps/5}$. Thus $H>rK^{\eps/5}$ throughout and $j_*\lesssim_r\log K$. We may assume $K$ is sufficiently large in terms of the fixed parameters, since for bounded $K$ the cardinality bounds suffice.

At each step we use $\gamma,\mathcal T,\mathcal P$ for the current curve, wave packets and grid squares of side $H$. Let $G=\sum_{T\in\mathcal T}v_TG_T$. Given $P$ centered at $(u_P,\tau_P)$, let
\[
  \mathcal T(P)=\{T\in\mathcal T: |u_P-u_T+\tau_P\gamma'(\xi_T)|\leqslant H^{1+\eps/5}\}, \quad M(P)=\max\{1,\#\mathcal T(P)\}.
\]
We call the wave packets in $\mathcal T(P)$ active at $P$ and consider the weighted sum
\[
  \mathcal E(\mathcal T,\mathcal P)= \sum_{P\in\mathcal P}\frac{1}{M(P)^2}\int_P |G|^6 .
\]
At $H=K$, the inequality $K^{1+\eps/5}\leqslant K^{1+\eps}$ gives $M(P)\leqslant M$. Hence it suffices to prove $\mathcal E(\mathcal T,\mathcal P)\lesssim_{\eps,C}K^\eps\#\mathcal T$.

At each step $j<j_*$ partition $[-1/2,1/2]$ into subintervals $\theta$ of length $r$ with centers $\xi_\theta$. Let $G_\theta$ be the sum over $\mathcal T_\theta=\{T\in\mathcal T:\xi_T\in\theta\}$. The change of variables $v=\xi_\theta+rv'$ in \eqref{eq:packets} at width $H$ induces the map
\[
  S_\theta(u,\tau)=(u',\tau') =\big(r(u+\tau\gamma'(\xi_\theta)),r^2\tau\big).
\]
In these coordinates the wave packet parameters are $\xi'_T=(\xi_T-\xi_\theta)/r$ and $u'_T=ru_T$. The tangent of $\gamma_{\xi_\theta,r}$ at $\xi'_T$ is $r^{-2}(\ell_T(\xi_\theta+rv')-\gamma(\xi_\theta)-rv'\gamma'(\xi_\theta))$. Hence for the rescaled sum $G'_\theta$ at width $rH$,
\[
  G_\theta(u,\tau)=r^{1/2} e^{2\pi i[u\xi_\theta+\tau\gamma(\xi_\theta)]} G'_\theta(S_\theta(u,\tau)).
\]
The sixth power exactly cancels the Jacobian $\det S_\theta=r^3$. For every measurable $E\subset\R^2$,
\[
  \int_E|G_\theta|^6=r^3\int_E |G'_\theta(S_\theta(u,\tau))|^6\,du\,d\tau =\int_{S_\theta E}|G'_\theta|^6 .
\]
The cutoff is unchanged since $H(v-\xi_T)=rH(v'-\xi'_T)$. Rectangles of dimensions $(rH)^{-1}\times rH$ in $(\xi'_T,u'_T)$ pull back to $H^{-1}\times H$ rectangles in $(\xi_T,u_T)$, preserving the multiplicity bound.

Let $M_\theta(P)=\#(\mathcal T_\theta\cap\mathcal T(P))$ for each $P$. When $M_\theta(P)>0$ cover $S_\theta(2P)$ by all grid squares $P'$ of side $rH$ meeting it. Let $\mathcal P'_\theta$ be the collection of distinct squares so obtained as $P$ varies. Each image $S_\theta(2P)$ meets $O(1)$ such $P'$ since $\|S_\theta\|\lesssim r$. Each $T\in\mathcal T_\theta$ satisfies
\[
  \frac{u'-u'_T+\tau'\gamma_{\xi_\theta,r}'(\xi'_T)}{rH} =\frac{u-u_T+\tau\gamma'(\xi_T)}H .
\]
The center of $P'$ lies within $O(rH)$ of $S_\theta(u_P,\tau_P)$, so the normalized displacement changes by $O(1)$. As $(rH)^{\eps/5}+O(1)\leqslant H^{\eps/5}$ for large $K$, every wave packet active at $P'$ comes from $\mathcal T_\theta\cap\mathcal T(P)$. In particular the rescaled multiplicity satisfies $M'(P')\leqslant M_\theta(P)$.

Since $\tau_{P'}=r^2\tau_P+O(rH)$, iteration gives
\[
  \frac{|\tau_{P'}|}{(rH)^2}\leqslant\frac{|\tau_P|}{H^2}+\frac{C}{rH} \lesssim1+\sum_{i=1}^{j+1}\frac1{r^iK}\lesssim1.
\]
Each square produces $O(r^{-1})$ squares in total at the next step. Since $j_*\lesssim_r\log K$, the total remains polynomial in $K$. On $P$, wave packets outside $\mathcal T(P)$ have normalized displacement at least $H^{\eps/5}-O(1)\gtrsim_r K^{\eps^2/25}$. Their sum is $O(K^{-D})$ for every $D>0$, even after summation over the squares.

We next decouple the sum $\sum_\theta G_\theta$ on $P$. Let $\chi$ be a nonnegative Schwartz function of integral one with $\supp\widehat\chi\subset B(0,1)$, obtained by squaring the modulus of a nonzero Schwartz function with Fourier support in $B(0,1/2)$ and normalizing. The cutoff
\[
  \chi_P=\mathbf1_{(3/2)P}*\big[r^4\chi(r^2\,\cdot)\big]
\]
satisfies $0\leqslant\chi_P\leqslant1$ and $\supp\widehat{\chi_P}\subset B(0,r^2)$. Since $r^2H\gtrsim_r K^{\eps/5}$, we have $\chi_P\geqslant1/2$ on $P$ and
\[
  \int_{\R^2\setminus 2P}\chi_P \lesssim H^2\int_{|z|\geqslant r^2H/4}\chi(z)\,dz=O(K^{-D}).
\]

To decouple $\chi_P G_\theta$ we compare the rescaled curve with a parabola. After $j$ steps its second derivative is the initial $\gamma''$ evaluated at $\xi_0+r^jv$ for some $\xi_0$. Hence, for $|v|\leqslant1$,
\[
  \gamma(v)=\gamma(0)+\gamma'(0)v+\tfrac12\gamma''(0)v^2 +O(\Omega(2r^j)).
\]
Choose $j_0$ so that $\Omega(2r^{j_0})\leqslant r^2$. On the Fourier support of $G_\theta$ we have $w=\ell_T(v)$ and $|v-\xi_T|\lesssim H^{-1}$ for some $\xi_T\in\theta$, whence $|w-\gamma(v)|\lesssim H^{-2}$. Convolution with $\widehat{\chi_P}$ changes each coordinate by at most $r^2$. Thus for $j_0\leqslant j<j_*$, since $H^{-1}\leqslant r^2$ for large $K$, the Fourier support of $\chi_PG_\theta$ satisfies $|v|\leqslant1$ and
\[
  \dist(v,\theta)\lesssim r^2,\quad |w-\gamma(0)-\gamma'(0)v-\tfrac12\gamma''(0)v^2|\lesssim r^2.
\]

For $j_0\leqslant j<j_*$ and any subcollection of the intervals $\theta$, we claim that
\begin{equation}\label{eq:bd}
  \Big\|\sum_\theta\chi_PG_\theta\Big\|_6^6 \lesssim_\eps r^{-\eps/10} \Big(\sum_\theta\|\chi_PG_\theta\|_6^2\Big)^3 .
\end{equation}
In the frequency coordinates
\[
  v'=v/2,\quad w'=\frac{w-\gamma(0)-\gamma'(0)v}{2\gamma''(0)},
\]
we have $|v'|\leqslant1/2$ and $|w'-(v')^2|\lesssim r^2$ uniformly since $|\gamma''(0)|\sim1$. Apply \cite[Theorem~1.1]{BD} with $n=2$, $p=6$ and thickness a sufficiently large constant times $r^2$, choosing the loss to give $r^{-\eps/10}$ after taking sixth powers. On this support the cap projections are Fourier projections $P_I$ to strips $v'\in I$ of width $\sim r$. The one-dimensional Riesz projection theorem and Fubini give $\|P_I\|_{L^6\to L^6}\lesssim1$. Each strip meets $O(1)$ of the sets $\supp\widehat{\chi_PG_\theta}$ and conversely. Hence
\[
  \sum_I\Big\|P_I\Big(\sum_\theta\chi_PG_\theta\Big)\Big\|_6^2
  \lesssim\sum_I\sum_{\theta:\,P_I(\chi_PG_\theta)\ne0}\|\chi_PG_\theta\|_6^2
  \lesssim\sum_\theta\|\chi_PG_\theta\|_6^2.
\]
This proves \eqref{eq:bd} uniformly in $r$ and $j$. During the first $j_0$ steps the triangle inequality and Cauchy--Schwarz give the same estimate with a constant depending on $r$.

By the decay estimate above, it suffices on $P$ to sum over $M_\theta(P)>0$. On this subcollection, H\"older's inequality and $\sum_\theta M_\theta(P)\leqslant M(P)$ give
\[
  \Big(\sum_\theta\|\chi_PG_\theta\|_6^2\Big)^3 \leqslant M(P)^2\sum_\theta\frac{\|\chi_PG_\theta\|_6^6}{M_\theta(P)^2}.
\]
Using the tail bound for $\chi_P$ and the polynomial bound on $\|G_\theta\|_\infty$, we deduce for $j_0\leqslant j<j_*$
\begin{equation}\label{eq:local}
  \frac{1}{M(P)^2}\int_P|G|^6 \lesssim_\eps r^{-\eps/10} \sum_{\theta:\,M_\theta(P)>0}\frac{1}{M_\theta(P)^2} \int_{2P}|G_\theta|^6+O(K^{-D}).
\end{equation}
Fix $\theta$. By injectivity, the bound $\sum_P\mathbf1_{2P}\lesssim1$ persists on the images $S_\theta(2P)$. If $x\in P'$, then $M'(P')\leqslant M_\theta(P)$ whenever $M_\theta(P)>0$ and $x\in S_\theta(2P)$. Thus
\[
  \sum_{P:\,M_\theta(P)>0} \frac{\mathbf1_{S_\theta(2P)}(x)}{M_\theta(P)^2} \lesssim \frac{1}{M'(P')^2},\quad P'\in\mathcal P'_\theta.
\]
Integrating against $|G'_\theta|^6$ and changing variables gives
\[
  \sum_{P:\,M_\theta(P)>0} \frac{1}{M_\theta(P)^2}\int_{2P}|G_\theta|^6 \lesssim \sum_{P'\in\mathcal P'_\theta} \frac{1}{M'(P')^2}\int_{P'}|G'_\theta|^6 .
\]
The coefficient of $r^{-\eps/10}$ in \eqref{eq:local} and the overlap constant are independent of $r$ and $j$. Taking $r$ small enough to absorb their product into $r^{-\eps/10}$, we obtain for $j_0\leqslant j<j_*$
\[
  \mathcal E(\mathcal T,\mathcal P) \leqslant r^{-\eps/5}\sum_\theta\mathcal E(\mathcal T'_\theta,\mathcal P'_\theta) +O(K^{-D}),
\]
where $\mathcal T'_\theta$ denotes the rescaled family. The first $j_0$ steps cost a bounded factor since $r$ and $j_0$ are independent of $K$.

At the last step, for each of the $O(H)$ frequency intervals of length $H^{-1}$, activity at $P$ confines $u_T$ to an interval of length $O(H^{1+\eps/5})$ since $|\tau_P|H^{-1}\lesssim H$. The grid bound gives $M(P)\lesssim H^{1+\eps/5}$. The slice normalization and $|G_T|\lesssim H^{-1/2}$ give
\[
  \iint_{|\tau|\lesssim H^2}|G_T(u,\tau)|^6\,du\,d\tau \lesssim H^2\|G_T\|_\infty^4\|\psi\|_2^2\lesssim1 .
\]
By H\"older's inequality on $\mathcal T(P)$ and disjointness of the squares, up to rapidly decreasing errors,
\[
  \mathcal E(\mathcal T,\mathcal P) \lesssim\sum_P M(P)^3\sum_{T\in\mathcal T(P)}\int_P|G_T|^6 \lesssim H^4\#\mathcal T ,
\]
using $M(P)^3\lesssim H^4$. The families $\mathcal T_\theta$ partition the wave packets at each step and $r^{-j_*}\leqslant K$, so the accumulated errors still decay rapidly. At the stopping width $H=r^{j_*}K$ the combined loss satisfies $r^{-j_*\eps/5} H^4\leqslant K^{\eps/5}K^{4\eps/5}=K^\eps$. This proves the lemma.
\end{proof}

\subsection{Sampling and time slices}

\begin{proof}[Proof of Proposition~\ref{prop:tests}]
Fix $0<\eta\leqslant1$ and a block $\mathcal U'\times\mathcal T'$ as above. Summing the tail estimate following \eqref{eq:edge} over the $K$ directions gives a discarded row sum of $O(K^{-D})$ for every $D>0$. Up to this error and a row factor of modulus at most one, we may therefore sample
\[
  G(u,\tau)=\sum_{T\in\mathcal T'}v_TG_T(u,\tau)
\]
both in the plane and on a fixed time slice.

In either case the Fourier support is contained in a fixed compact set by \eqref{eq:packets}. Let $\mathcal S$ be the samples under consideration and let $Y$ contain their $K$-neighborhood. Choose a Schwartz function $\chi$ with $\widehat\chi=1$ near the Fourier support. If $p\geqslant1$, H\"older's inequality and $G=G*\chi$ give
\[
  \sum_{z\in\mathcal S}|G(z)|^p \lesssim_p\int |G(w)|^p\sum_{z\in\mathcal S}|\chi(z-w)|\,dw \lesssim_p\int_Y |G|^p+O(K^{-D}).
\]
Here the sum over $z$ is uniformly bounded by separation, and the integral outside $Y$ is at most $\#\mathcal S\,\|G\|_\infty^p\int_{|w|\geqslant K}|\chi(w)|\,dw$. Both $\#\mathcal S$ and $\|G\|_\infty$ are polynomially bounded in $K$ for fixed $m$.

To prove \textup{(\ref{it:sixth})}, take $p=6$. Let $\mathcal S$ be the samples from $\mathcal U'$ and let $Y$ be the union of the grid squares of side $K$ meeting their $K$-neighborhood. Since $K\sim R^{1/m}$ and $m\geqslant2$, we have $K^\eta=o(R^\eta)$. Associate to each square in $Y$ a sample $(u,\tau)$ within $O(K)$ of its center. Every wave packet counted at the center satisfies
\[
  |u-u_T+\tau\gamma'(\xi_T)|\leqslant K^{1+\eta}+O(K)\leqslant R^\eta K
\]
for large $R$. All these wave packets are neighbors of the same row by \eqref{eq:edge}, so Lemma~\ref{lem:refined} with $\eps=\eta$ and $M=B$ gives
\[
  \sum_{U\in\mathcal U'}|(M_{ab}\mathbf v)_U|^6 \lesssim_{\eta,m} K^\eta B^2\#\mathcal T'+O(K^{-D}).
\]
Summing over blocks gives \eqref{eq:tests} with loss $O_{\eta,m}(R^\eta)$.

To prove \textup{(\ref{it:slice})}, take $p=2$ and the block containing $T_0$. Let $\mathcal S$ be the $u$-coordinates of rows in $\mathcal U(T_0)$ at time $t_*$, so $\tau$ is fixed. Let $Y$ be the union of the grid intervals $I$ of length $R^\eta K/2$ meeting the $K$-neighborhood of $\mathcal S$. There are $O(1)$ such intervals since \eqref{eq:edge} gives $\operatorname{diam}\mathcal S\leqslant2R^\eta K$.

For each such $I$ let
\[
  \mathcal T_I=\{T\in\mathcal T': \dist(u_T-\tau\gamma'(\xi_T),I)\leqslant K^{1+\eta}\}.
\]
As for squares, choose $u_I\in\mathcal S$ within $K$ of $I$. Every $T\in\mathcal T_I$ is adjacent to this row, since
\[
  |u_I-u_T+\tau\gamma'(\xi_T)| \leqslant K+|I|+K^{1+\eta}\leqslant R^\eta K .
\]
Thus $\#\mathcal T_I\leqslant B$, and on $I$ the other wave packets contribute $O(K^{-D})$ by the decay of $\widehat\psi$.

The spacing $K/16$ leaves $O(R^\eta)$ possible $u_T$ in $\mathcal T_I$ for each $\xi_T$. Distinct $\xi_T$ are $K^{-1}$-separated, so \eqref{eq:packets} gives
\[
  \sum_{T\in\mathcal T_I}\mathbf1_{\supp\widehat{G_T(\cdot,\tau)}}(v) \leqslant \#\{T\in\mathcal T_I:|v-\xi_T|\leqslant C/K\}\lesssim R^\eta.
\]
By Plancherel and Cauchy--Schwarz on the Fourier side,
\begin{align*}
  \int_I|G(u,\tau)|^2\,du &\lesssim\Big\|\sum_{T\in\mathcal T_I}v_TG_T(\cdot,\tau)\Big\|_2^2 +O(K^{-D})\\
  &\lesssim R^\eta\sum_{T\in\mathcal T_I}\|G_T(\cdot,\tau)\|_2^2 +O(K^{-D})\lesssim R^\eta B .
\end{align*}
Summing over $I$ and applying the sampling bound gives the desired bound with loss $O_{\eta,m}(R^\eta)$.

Fix $m$ and take $\eta=1/n$ with $n\geqslant2$. Choose $R_n\to\infty$ strictly increasing so that for $R\geqslant R_n$ the two losses are at most $R^{2/n}$ and the truncation error is at most $R^{-3}$, uniformly in $\mathcal U,\mathcal T$ and $\mathbf v$. Taking $\eta_R=1/n$ on $[R_n,R_{n+1})$ suffices since $2/n\to 0^+$.
\end{proof}

\section{Selection and entropy of paths}\label{sec:paths}

To recover the entropy of the row time $t_a$, we compare the number of predecessors of a column with $t_a$ free and with $t_a$ fixed. This requires both bounds of Proposition~\ref{prop:tests} on a single family of paths in \eqref{eq:product}, with comparable amplitudes at each level.

\subsection{Selection of a common family}

\begin{definition}[Vertex families]\label{def:family}
A \emph{vertex family} $\mathcal V=(\mathcal V_a)_a$ consists of a set of reachable vertices at each level and all edges of Definition~\ref{def:edges} between successive sets. We require the directions at level one to lie in the mass class selected in \eqref{eq:product}. Let $N_a=\#\mathcal V_a$ at each level and, for $b=a+1/m$, let
\[
  E_{ab}=\#\{(U,T)\in\mathcal V_a\times\mathcal V_b: U\text{ and }T\text{ are adjacent}\}.
\]
\end{definition}

At each level $a$ let $C_a$ range over the diagonal contractions supported on $\mathcal V_a$. Let $\mathcal A(\mathcal V)$ be the maximum of $\|f_0\|_{\ell^q(S)}$ obtained from the recursion
\begin{equation}\label{eq:rec}
  f_1=R^{1/2-\omega_R}C_1\mathbf1,\quad f_a=C_aM_{ab}f_b,\quad b=a+1/m.
\end{equation}
The maximum is attained by compactness. By convexity in each entry of $C_1$ we may take $|C_1|=1$ on $\mathcal V_1$. Given $\mathcal U\subset\mathcal V_a$, let $\mathcal V[\mathcal U]$ denote the restriction of level $a$ to $\mathcal U$, with all other vertex sets unchanged. If $\mathcal V_a=\bigsqcup_j \mathcal U_j$, then $C_a=\sum_j\mathbf1_{\mathcal U_j}C_a$. By linearity in $C_a$ and the triangle inequality,
\[
  \mathcal A(\mathcal V)\leqslant\sum_j\mathcal A(\mathcal V[\mathcal U_j]).
\]

Let $\lambda=(\log R)^{-1/3}$ and $H=R^\lambda$, so
\[
  \log_R H=\lambda\to 0^+,\quad H^{-\lambda}(\log R)^{m+1}\to 0^+ .
\]
Degrees far above the mean occur on few vertices, and those far below it account for few edges. To control both contributions, we choose $\mathcal V$ maximizing
\begin{equation}\label{eq:minimal}
  \mathcal A(\mathcal V) \Big(\prod_a N_a\prod_{a<b}E_{ab}\Big)^{-\lambda}
\end{equation}
over all families with $\mathcal A(\mathcal V)>0$. The product lies between $1$ and $R^{O_m(1)}$. Comparing with the full family in \eqref{eq:product} gives
\[
  \|F\|_{\ell^q(S)}\lesssim_m H^{C_m}\mathcal A(\mathcal V) \lesssim_{\eps,m}R^\eps\mathcal A(\mathcal V).
\]
If restricting to $\mathcal V'\subset\mathcal V$ reduces any vertex or edge count by a factor of at least $H$, maximality gives $\mathcal A(\mathcal V')\leqslant H^{-\lambda}\mathcal A(\mathcal V)$. Every vertex has a neighbor at each adjacent level, since otherwise deleting it would preserve $\mathcal A$ and increase \eqref{eq:minimal}. In particular the mean degrees $B_{ab}^+=E_{ab}/N_a$ and $B_{ab}^-=E_{ab}/N_b$ are both at least one.

\begin{lemma}\label{lem:selection}
Fix $m$. For each sufficiently large $R$ along the sequence in \eqref{eq:failure}, let $\mathcal V$ maximize \eqref{eq:minimal}. With $N_a,E_{ab},B_{ab}^\pm$ computed in $\mathcal V$, there exist a subfamily $\mathcal G\subset\mathcal V$ and amplitudes $h_a>0$ with the following properties.

\begin{enumerate}
\item\label{it:degrees} At each level $a$, $\#\mathcal G_a\geqslant N_a/H$. For consecutive $a<b$, the forward degrees in $\mathcal G$ lie in $[B_{ab}^+/H,HB_{ab}^+]$ and the backward degrees are at most $HB_{ab}^-$.

\item\label{it:amplitudes} We have $h_1=R^{1/2-\omega_R}$ and $\|F\|_{\ell^q(S)}^q\lesssim_{\eps,m}R^\eps N_0h_0^q$ for every $\eps>0$.

\item\label{it:ratios} Given consecutive $a<b$, let $B_{ab}^{\mathrm{time}}$ be the largest number of predecessors in $\mathcal G_a$ of a vertex in $\mathcal G_b$ at a single time. Then for every $\eps>0$,
\begin{equation}\label{eq:rows}
  \left(\frac{h_a}{h_b}\right)^2
  \lesssim_{\eps,m} R^\eps B_{ab}^+
  \min\left\{\frac{B_{ab}^+}{K}, (B_{ab}^-)^{-1/3},
  \frac{1}{B_{ab}^{\mathrm{time}}}\right\}.
\end{equation}
\end{enumerate}
\end{lemma}

\begin{proof}
At consecutive levels $a<b$ let $\mathcal D_a^+$ be the rows of forward degree greater than $HB_{ab}^+$ and $\mathcal D_b^-$ the columns of backward degree greater than $HB_{ab}^-$ in $\mathcal V$. Counting the $E_{ab}$ edges at either end gives
\[
  \#\mathcal D_a^+\leqslant\frac{E_{ab}}{HB_{ab}^+}=\frac{N_a}{H},\quad
  \#\mathcal D_b^-\leqslant\frac{E_{ab}}{HB_{ab}^-}=\frac{N_b}{H}.
\]
Discard these sets at each step. By \eqref{eq:minimal} each discarded family contributes at most $H^{-\lambda}\mathcal A(\mathcal V)$. Choose maximizing diagonals $C_a$ on the remaining vertices, with $|C_1|=1$ on the surviving terminal set $\mathcal G_1$. Subadditivity over the $m$ steps gives
\[
  \|f_0\|_{\ell^q(S)}\geqslant (1-2mH^{-\lambda})\mathcal A(\mathcal V)
  \gtrsim_m H^{-C_m}\|F\|_{\ell^q(S)}\gtrsim_m R^{-1},
\]
since $H^{-\lambda}\to 0^+$, $\log_R H\to 0^+$ and $\|F\|_{\ell^q(S)}\gtrsim R^{-1/2}$.

By \eqref{eq:rec}, restricting $C_a$ leaves $f_b$ unchanged for $b>a$, so we choose $\mathcal G_a$ and $h_a$ in decreasing order of $a$. Once $\mathcal G_b$ is fixed, let $\mathcal B_a\subset\mathcal V_a$ consist of the rows with fewer than $B_{ab}^+/H$ neighbors in $\mathcal G_b$. Restricting levels $a,b$ to $\mathcal B_a,\mathcal G_b$ preserves $C_b$. The number of edges between these levels satisfies
\[
  \sum_{U\in\mathcal B_a}\#\{T\in\mathcal G_b:T\text{ is adjacent to }U\}
  \leqslant\frac{\#\mathcal B_a}{H}B_{ab}^+
  \leqslant\frac{E_{ab}}{H}.
\]
Thus \eqref{eq:minimal} bounds the resulting initial norm by $H^{-\lambda}\mathcal A(\mathcal V)$.

To group the remaining amplitudes into dyadic classes, we first bound their range. Summing \eqref{eq:envelope} over $x_b$ and then over the $K$ possible directions $\theta_b$ gives
\[
  \sum_T |M_{ab}(U,T)|\lesssim K\cdot K^{-1/2}=(L_b/L_a)^{1/2}.
\]
Multiplying these bounds from $a$ to $1$ gives $\|f_a\|_\infty\lesssim_m(L_1/L_a)^{1/2}h_1\lesssim R$. From $0$ to $a$ the product is $O_m(L_a^{1/2})$. Thus entries with $|f_a|\leqslant R^{-4}$ contribute at most $O_m((\#S)^{1/q}L_a^{1/2}R^{-4})=O_m(R^{-3})$ to $\|f_0\|_{\ell^q(S)}$.

Let $j\in\mathbb Z$ and write $\mathcal U_j=\{U\in\mathcal V_a\setminus\mathcal B_a:\max\{R^{-4},2^{j-1}\}<|f_a(U)|\leqslant2^j\}$. Only $O_m(\log R)$ classes are nonempty. Let $f_0^{(j)}$ be the initial vector with $C_a$ restricted to $\mathcal U_j$. Expanding $C_a$ over the classes $\mathcal U_j$ gives
\[
  \|f_0\|_{\ell^q(S)} \lesssim_m (\log R)\max_j\|f_0^{(j)}\|_{\ell^q(S)} +H^{-\lambda}\mathcal A(\mathcal V)+R^{-3}.
\]
We choose the classes inductively so that after $k$ steps
\[
  \|f_0\|_{\ell^q(S)}
  \gtrsim_m(\log R)^{-k}\mathcal A(\mathcal V).
\]
The case $k=0$ follows from the estimate after removing the vertices of large degree. Suppose the bound holds for some $k<m$. Since $\mathcal A(\mathcal V)\gtrsim_m R^{-1}$, the two errors in the dyadic decomposition satisfy
\[
  \frac{H^{-\lambda}\mathcal A(\mathcal V)+R^{-3}}
       {\|f_0\|_{\ell^q(S)}}
  \lesssim_m(\log R)^k\big(H^{-\lambda}+R^{-2}\big)\to0^+.
\]
Thus a maximizing index $j$ satisfies $\|f_0^{(j)}\|_{\ell^q(S)}\gtrsim_m(\log R)^{-1}\|f_0\|_{\ell^q(S)}$, which gives the bound at step $k+1$. Let $\mathcal G_a=\mathcal U_j$ and $h_a=2^j$, and restrict $C_a$ to $\mathcal G_a$. By \eqref{eq:rec}, subsequent restrictions preserve $h_a/2\leqslant|f_a|\leqslant h_a$ on $\mathcal G_a$. After $m$ steps,
\[
  (\log R)^{-m}\mathcal A(\mathcal V)\lesssim_m \|f_0\|_{\ell^q(S)} \leqslant\min\{\mathcal A(\mathcal G),N_0^{1/q}h_0\}.
\]
By \eqref{eq:minimal} the first upper bound rules out a drop by a factor of $H$ in any $N_a$, proving \textup{(\ref{it:degrees})}. The second gives the estimate in \textup{(\ref{it:amplitudes})}.

To prove \textup{(\ref{it:ratios})}, use $\|f_b\|_\infty\leqslant h_b$ in \eqref{eq:rec} and \eqref{eq:envelope} to obtain
\[
  \frac{h_a}{2h_b}\leqslant \frac{|(M_{ab}f_b)_U|}{h_b} \lesssim HB_{ab}^+ K^{-1/2},\quad U\in\mathcal G_a.
\]
Squaring gives the first term in \eqref{eq:rows}. The other two follow by applying Proposition~\ref{prop:tests} to $f_b/h_b$, first on $\mathcal G_a$, then on the neighbors of a column at a time attaining $B^{\mathrm{time}}_{ab}$. We obtain
\begin{gather*}
  (\#\mathcal G_a)(h_a/h_b)^6 \lesssim_{\eps,m}R^{\eps/2}(HB_{ab}^+)^2\#\mathcal G_b,\\
  B^{\mathrm{time}}_{ab}(h_a/h_b)^2 \lesssim_{\eps,m}R^{\eps/2}HB_{ab}^+ .
\end{gather*}
The sixth moment gives the middle term in \eqref{eq:rows}, since
\[
  \left((HB_{ab}^+)^2\frac{\#\mathcal G_b}{\#\mathcal G_a}\right)^{1/3} \leqslant H\left((B_{ab}^+)^2\frac{N_b}{N_a}\right)^{1/3} =HB_{ab}^+(B_{ab}^-)^{-1/3}.
\]
The slice estimate gives the last term. Since $\log_R H\to 0^+$, we have $H^2 R^{\eps/2}\leqslant R^\eps$ for large $R$.
\end{proof}

\subsection{Degrees and amplitudes}

With $m$ fixed, we have $s\leqslant\omega_R\leqslant5$, $1\leqslant B^{\mathrm{time}}_{ab}\leqslant N_a$ and polynomial bounds for $N_a,E_{ab}$. Pass to a subsequence along which $\omega_R$ and the base-$R$ logarithms of $N_a,E_{ab},B^{\mathrm{time}}_{ab}$ converge. Let $\omega=\lim_{R\to\infty}\omega_R$ and $n_0=\lim_{R\to\infty}\log_R N_0$. Write $\Delta A=A(b)-A(a)$ for consecutive levels $a<b$ and similarly for other increments. Let $A(0)=D(0)=0$ and define
\begin{equation}\label{eq:increments}
  \Delta A=\lim_{R\to\infty}\log_R B_{ab}^+,\quad \Delta D=\lim_{R\to\infty}\log_R B_{ab}^- .
\end{equation}
Let $\tau_{ab}=\lim_{R\to\infty}\log_R B^{\mathrm{time}}_{ab}$. By compatibility a row $U$ admits $K$ directions $\theta_b$, while a column $T$ fixes $\theta_a$ and admits at most $K^2$ times $t_a$. For fixed $(U,\theta_b)$ or $(T,t_a)$, the spacings in $x_b$ and $x_a$ are $L_b/16$ and at least $L_a/16$, respectively. Thus \eqref{eq:edge} gives
\[
  \#\{x_b:T\text{ adjacent to }U\}\lesssim R^{\eta_R},\quad
  \#\{x_a:U\text{ adjacent to }T\}\lesssim R^{\eta_R}K .
\]
Since $\eta_R\to 0^+$ and $\log_R K\to b-a$, we have $0\leqslant\Delta A,\tau_{ab}\leqslant b-a$ and $0\leqslant\Delta D\leqslant3(b-a)$. Summing the logarithms of $N_b/N_a=B_{ab}^+/B_{ab}^-$ yields
\[
  \lim_{R\to\infty}\log_R N_a=n_0+A(a)-D(a).
\]

Let $\At(0)=0$ and define
\begin{equation}\label{eq:diffbounds}
  \Delta\At=\min\{\Delta A,\,b-a-\Delta D/3,\,b-a-\tau_{ab}\}.
\end{equation}
The degree bounds give $0\leqslant\Delta\At\leqslant\Delta A$. Taking logarithms in \eqref{eq:rows}, using $\log_R K\to b-a$ and letting $R\to\infty$ and then $\eps\to0^+$ gives
\[
  2\limsup_{R\to\infty}\log_R\frac{h_a}{h_b} \leqslant\Delta A+\Delta\At-(b-a).
\]
Since $\prod_{a<b}(h_a/h_b)=h_0/h_1$ and $h_1=R^{1/2-\omega_R}$, summing over consecutive levels gives
\begin{equation}\label{eq:counts}
  \limsup_{R\to\infty}\log_R h_0\leqslant-\kappa,\quad \kappa=\omega-\tfrac12\big(A(1)+\At(1)\big).
\end{equation}

To compare $N_1$ with $\Sigma_R$, recall that each selected $\theta_1$ has mass at least $R^{-\omega_R}$ and admits $O_m(R^{\eta_R})$ terminal vertices by \eqref{eq:axis}. Hence
\[
  N_1R^{-2\omega_R}\leqslant\sum_{T\in\mathcal V_1}|\nu|(\theta_1(T))^2 \lesssim_m R^{\eta_R} \sum_{I\in\mathcal I_R}|\nu|(I)^2=R^{\eta_R}\Sigma_R .
\]
Combining this with Lemma~\ref{lem:selection}\textup{(\ref{it:amplitudes})}, the formula for $\lim\log_R N_1$ and \eqref{eq:counts}, we get
\begin{equation}\label{eq:endmass}
  \begin{aligned}
    \lim_{R\to\infty}\log_R\frac{\|F\|_{\ell^q(S)}^q}{\Sigma_R} &\leqslant D(1)-A(1)-q\kappa+2\omega\\
    &=D(1)+\At(1)-(q-2)\kappa .
  \end{aligned}
\end{equation}

\subsection{A probability measure on paths}

To interpret $D(1)$ in \eqref{eq:endmass}, let $\Pi=(\Pi_a)_a$ be uniform on the paths in $\mathcal G$ from level zero to level one. The forward degree bounds in Lemma~\ref{lem:selection}\textup{(\ref{it:degrees})} give
\[
  \frac{N_0}{H}\prod_{a<b}\frac{B_{ab}^+}{H} \leqslant\#\supp\Pi\leqslant N_0\prod_{a<b}(HB_{ab}^+) .
\]
As $m$ is fixed and $\log_R H\to 0^+$, we obtain
\[
  \lim_{R\to\infty}\log_R\#\supp\Pi =n_0+\sum_{a<b}\Delta A=n_0+A(1).
\]

Let $\theta_a$ be the direction of $\Pi_a$. For $\Pi_0=(x,t)$ let $S_y$, $0\leqslant y\leqslant2$, be the dyadic interval containing $t$ of length $L_{y/2}^2$, using the same formula for $L_{y/2}$ as in Section~\ref{sec:packets} also between grid points. Thus $S_{2a}=[t_a,t_a+L_a^2)$ and $S_y$ is fixed for $y\geqslant1$.

\begin{definition}[Normalized entropy]\label{def:entropy}
Let $Y,Z,W$ be finite-valued random variables. The \emph{normalized entropy} of $Y$ is
\[
  \HH_R(Y)=-\sum_{y\in\supp Y}\mathbb P(Y=y)\log_R\mathbb P(Y=y).
\]
The \emph{conditional entropy} is $\HH_R(Y\mid W)=\HH_R(Y,W)-\HH_R(W)$. The \emph{conditional mutual information} is $\MI_R(Y;Z\mid W)=\HH_R(Y\mid W)-\HH_R(Y\mid Z,W)$. Omitting $W$ means conditioning on a constant.
\end{definition}

To count lines in Section~\ref{sec:projection}, we need $\HH_R(Y\mid W)$ to control the size of each conditional support
\[
  \supp(Y\mid W=w)=\{y:\mathbb P(Y=y,W=w)>0\}
\]
uniformly in $w\in\supp W$. We obtain this uniformity by conditioning on a single event.

\begin{lemma}\label{lem:uniform}
Fix $m$ and a positive integer $\ell$. For each $R$ let $Y_1,\ldots,Y_\ell$ be functions of the random path $\Pi$. There are events $E=E_R$ with $-\log_R\mathbb P(E)\to0$ such that under the conditional law $\mathbb P(\cdot\mid E)$
\begin{equation}\label{eq:uniform}
  \max_{Y,W}\ \max_{w\in\supp W} \big|\log_R\#\supp(Y\mid W=w)-\HH_R(Y\mid W)\big|\to 0 .
\end{equation}
Here $Y,W$ range over subtuples of $(Y_1,\ldots,Y_\ell)$.
\end{lemma}

\begin{proof}
Let $\Omega$ be the original set of paths and $\mathcal F$ the collection of all subtuples of the list, viewed as maps on $\Omega$. Since $\#\Omega$ is polynomially bounded in $R$, the cardinalities $\#Z^{-1}(z)$, $z\in Z(\Omega)$, lie in $O(\log R)$ dyadic ranges for each $Z\in\mathcal F$. By dyadic pigeonholing over the paths, successively for each $Z\in\mathcal F$, we find $E_0\subset\Omega$ with $\#E_0\geqslant(\log R)^{-C}\#\Omega$ and dyadic numbers $d_Z$ such that
\[
  d_Z\leqslant\# Z^{-1}(z)<2d_Z,\quad Z\in\mathcal F,\quad z\in Z(E_0).
\]
Here $C$ depends only on $m$ and the size of the list.

Starting with $E=E_0$, delete $E\cap Z^{-1}(z)$ whenever
\[
  0<\#(E\cap Z^{-1}(z))< \frac{d_Z\#E_0}{2\#\mathcal F\,\#\Omega}.
\]
The sets $Z^{-1}(z)$, $z\in Z(E_0)$, are disjoint for fixed $Z$ and each contains at least $d_Z$ paths. Each pair $(Z,z)$ accounts for at most one deletion. Thus
\[
  \#E_0-\#E\leqslant
  \sum_{Z\in\mathcal F}\frac{\#\Omega}{d_Z}\,
  \frac{d_Z\#E_0}{2\#\mathcal F\,\#\Omega}
  =\frac12\#E_0.
\]
Hence $\mathbb P(E)\geqslant\tfrac12(\log R)^{-C}$ and $-\log_R\mathbb P(E)\to 0$.

Now give $E$ the uniform probability measure. Applying the bounds on $\#(E\cap Z^{-1}(z))$ to $Z=(Y,W)$ and $Z=W$ gives, for $(y,w)\in\supp(Y,W)$,
\[
  (\log R)^{-C}\leqslant \frac{d_W}{d_{(Y,W)}} \frac{\#(E\cap(Y,W)^{-1}(y,w))}{\#(E\cap W^{-1}(w))} \leqslant(\log R)^C
\]
after increasing $C$. The second ratio is $\mathbb P(Y=y\mid W=w)$. Thus $-\log_R\mathbb P(Y=y\mid W=w)$ differs from $\log_R(d_W/d_{(Y,W)})$ by at most $C\log_R\log R$. The same holds for its mean $\HH_R(Y\mid W)$ and, since the conditional probabilities sum to one, for $\log_R\#\supp(Y\mid W=w)$ at every $w$. This proves \eqref{eq:uniform}.
\end{proof}

Apply Lemma~\ref{lem:uniform} simultaneously to the vertices, directions, time intervals $S_{j/m}$, $0\leqslant j\leqslant2m$, and the random variables $W_i^y$ of Definition~\ref{def:line} at all admissible grid parameters. We use the uniform law on $E$ from now on. Writing $\Omega$ for the original path space, we have
\[
  \HH_R(\Pi)=\log_R\#E
  =\log_R\#\Omega+\log_R\frac{\#E}{\#\Omega}\to n_0+A(1).
\]

All joint entropies are bounded by $\HH_R(\Pi)$. Keeping $m$ fixed, pass to a subsequence as $R\to\infty$ and denote the limits of $\HH_R$ and $\MI_R$ by $\HH_m$ and $\MI_m$, respectively. We say that $W$ determines $Y$ if $\HH_m(Y\mid W)=0$, with the same convention for the limit as $m\to\infty$.

\begin{lemma}\label{lem:paths}
For grid points $0\leqslant a\leqslant b\leqslant1$,
\begin{equation}\label{eq:path}
  \HH_{m}(\Pi_a,\Pi_b)=n_0+A(b)-D(a).
\end{equation}
\end{lemma}

\begin{proof}
Given $\Pi_a$ and $\theta_b$, nesting fixes $t_v$ and $\theta_v$ for $a\leqslant v\leqslant b$. By \eqref{eq:edge} each successive $x_v$ has $O(R^{\eta_R})$ choices. As $m$ is fixed and $\eta_R\to 0^+$,
\[
  \HH_{m}((\Pi_v)_{a\leqslant v\leqslant b}\mid\Pi_a,\theta_b)=0.
\]
Thus the endpoints determine the segment. By Lemma~\ref{lem:selection}\textup{(\ref{it:degrees})} and \eqref{eq:increments}, each step adds at most $\Delta D$ to the entropy backwards and $\Delta A$ forwards. Extending in both directions gives
\[
  \HH_{m}(\Pi)\leqslant D(a)+\HH_{m}(\Pi_a,\Pi_b)+A(1)-A(b).
\]
Starting at level $a$ gives
\[
  \HH_{m}(\Pi_a,\Pi_b)\leqslant\lim_{R\to\infty}\log_R N_a+A(b)-A(a) =n_0+A(b)-D(a).
\]
Since $\HH_{m}(\Pi)=n_0+A(1)$, equality holds throughout.
\end{proof}

Taking $a=b$ in \eqref{eq:path} gives $\HH_{m}(\Pi_a)=n_0+A(a)-D(a)$. Subtracting the marginal entropies yields
\begin{equation}\label{eq:back}
  \HH_{m}(\Pi_b\mid\Pi_a)=A(b)-A(a),\quad \HH_{m}(\Pi_a\mid\Pi_b)=D(b)-D(a).
\end{equation}
Since $\Pi_0,\theta_a$ determine $\Pi_a$, we have $\HH_{m}(\theta_a\mid\Pi_0)=\HH_{m}(\Pi_a\mid\Pi_0)=A(a)$. Likewise $\Pi_0,\Pi_b$ determine $\Pi_a$, whence
\[
  \HH_{m}(\Pi_b\mid\Pi_0,\Pi_a) =\HH_{m}(\Pi_b\mid\Pi_0)-\HH_{m}(\Pi_a\mid\Pi_0) =A(b)-A(a).
\]
This equals $\HH_{m}(\Pi_b\mid\Pi_a)$ by \eqref{eq:back}. Since $S_y$ is a function of $\Pi_0$, the data processing inequality gives, for grid points $0\leqslant y\leqslant2$,
\begin{equation}\label{eq:markov}
  \MI_{m}(S_y;\Pi_b\mid\Pi_a)\leqslant\MI_{m}(\Pi_0;\Pi_b\mid\Pi_a)=0 .
\end{equation}

\subsection{Limiting entropies}

Let $m\to\infty$ through powers of two. Extend $A,\At,D$ linearly between grid points. Since $0\leqslant\Delta\At\leqslant\Delta A\leqslant b-a$ and $0\leqslant\Delta D\leqslant3(b-a)$, their Lipschitz constants are at most $1,1,3$, respectively, and $A-\At$ is nondecreasing. Along a subsequence $A,\At,D$ converge uniformly and the bounded scalars $n_0,\omega,\kappa$ converge. We keep the same notation for their limits.

To vary one parameter in a joint entropy, we use the chain rule
\[
  -\HH_m(X\mid X')\leqslant\HH_m(Y,X')-\HH_m(Y,X) \leqslant\HH_m(X'\mid X).
\]
When $(X,X')=(\Pi_a,\Pi_b)$ with $a\leqslant b$, the difference lies in $[-3(b-a),b-a]$ by \eqref{eq:back}. Nesting of the direction and time intervals leaves only $\HH_m(\theta_b\mid\theta_a)\leqslant b-a$ and $\HH_m(S_y\mid S_z)\leqslant z-y$ for $y\leqslant z$ to consider. Every fixed tuple $Y$ with dyadic parameters, including the variables $W_i^y$, occurs on all sufficiently fine grids. Since $N_0\leqslant\#S\lesssim R^2$ and $A(1)\leqslant1$,
\[
  0\leqslant\HH_m(Y)\leqslant\HH_m(\Pi)=n_0+A(1)\leqslant3.
\]
A diagonal subsequence gives $\HH_m(Y)\to\HH(Y)$ simultaneously for all such tuples. Conditional entropy and mutual information converge by the chain rule. We write $\MI$ for the limit of $\MI_m$.

The limiting entropies extend by continuity in $a$ for $\Pi_a,\theta_a$ and in $y$ for $S_y$. Thus \eqref{eq:path}, \eqref{eq:back} and \eqref{eq:markov} hold for real parameters with $\HH,\MI$ in place of $\HH_m,\MI_m$. We treat $W_i^y$ in Section~\ref{sec:proof}.

\subsection{Time entropy and the critical moment}

To bound the contribution of $S_{2a}$ from below, we compare the full backward entropy $D(b)-D(a)$ in \eqref{eq:back} with the bound at fixed time obtained by summing \eqref{eq:diffbounds}. The resulting difference is an increment of
\begin{equation}\label{eq:r}
  Q(y)=D(y/2)+\At(y/2)-y/2,\quad 0\leqslant y\leqslant2.
\end{equation}

\begin{proposition}\label{prop:time}
For $0\leqslant a\leqslant b\leqslant1$,
\begin{equation}\label{eq:time}
  Q(2b)-Q(2a)\leqslant\HH(S_{2a}\mid\Pi_b).
\end{equation}
The limiting exponent in \eqref{eq:failure} also satisfies
\begin{equation}\label{eq:objective}
  \lim_{R\to\infty}\log_R\frac{\|F\|_{\ell^q(S)}^q}{\Sigma_R} \leqslant1-(q-2)\kappa+Q(1).
\end{equation}
\end{proposition}

\begin{proof}
Take dyadic $a,b$ and a grid containing them. The interval $S_{2a}$ specifies $S_{2v}$ and hence $t_v$ whenever $a\leqslant v<b$. At each backward step this leaves at most $B^{\mathrm{time}}_{v,v+1/m}$ choices for $\Pi_v$ given $\Pi_{v+1/m}$. Thus on this grid
\[
  \HH_m(\Pi_a\mid\Pi_b,S_{2a})\leqslant\sum_{a\leqslant v<b}\tau_{v,v+1/m}.
\]
By \eqref{eq:diffbounds}, both $\tau_{v,v+1/m}$ and $\Delta D/3$ are at most $1/m-\Delta\At$ at each step. Summing over $v$, letting $m\to\infty$ and using continuity, we obtain for $0\leqslant a\leqslant b\leqslant1$
\begin{equation}\label{eq:fixedtime}
  \max\left\{\HH(\Pi_a\mid\Pi_b,S_{2a}),\frac{D(b)-D(a)}3\right\} \leqslant b-a-\At(b)+\At(a).
\end{equation}
Since $\Pi_a$ specifies $S_{2a}$, the chain rule and the first bound in \eqref{eq:fixedtime} yield
\begin{align*}
  \HH(S_{2a}\mid\Pi_b) &=D(b)-D(a)-\HH(\Pi_a\mid\Pi_b,S_{2a})\\
  &\geqslant D(b)-D(a)-(b-a)+\At(b)-\At(a)=Q(2b)-Q(2a)
\end{align*}
by \eqref{eq:back} and \eqref{eq:r}. This proves \eqref{eq:time}. Taking $a=1/2$ and $b=1$ gives $Q(2)-Q(1)\leqslant\HH(S_1\mid\Pi_1)=0$ since $S_1$ is fixed. Thus $D(1)+\At(1)=1+Q(2)\leqslant1+Q(1)$, and \eqref{eq:endmass} gives \eqref{eq:objective}.
\end{proof}

The second bound in \eqref{eq:fixedtime} and \eqref{eq:r} give
\begin{equation}\label{eq:Qincrement}
  Q(2b)-Q(2a)\leqslant 2\big(b-a-\At(b)+\At(a)\big),\quad 0\leqslant a\leqslant b\leqslant1.
\end{equation}
In particular $Q(y)\leqslant y$ since $Q(0)=0$ and $\At$ is nondecreasing.

\section{Reduction to the scale comparison}\label{sec:proof}

By \eqref{eq:objective}, the remaining task is to show that
\begin{equation}\label{eq:Q}
  Q(1)\leqslant1-\min\{2s,1\}+(q-2)\kappa .
\end{equation}
By \eqref{eq:counts}, $2\kappa=2\omega-A(1)-\At(1)$. To compare the angular growth $A$ with the time entropy in \eqref{eq:time}, we follow a line through $\Pi_0$ at two resolutions.

\subsection{Lines through the initial point}\label{subsec:lines}

Following the direction $\theta_i$ of a wave packet over a time interval $S_y$ introduces a transverse uncertainty of order $|S_y|\,|\theta_i|\sim R^{y-i}$.

\begin{definition}\label{def:line}
Fix $m$ and $R$. For a path with $\Pi_0=(x,t)$ and grid parameters $0\leqslant2i\leqslant y\leqslant1$, let $W_i^y$ be the triple consisting of $\theta_i$, $S_y$ and the dyadic interval of length $2^{\lfloor(y-i)\log_2R\rfloor}$ containing
\[
  x+(t-t_{\mathrm{mid}})\phi'(\xi_i),
\]
where $\xi_i$ and $t_{\mathrm{mid}}$ are the midpoints of $\theta_i$ and $S_y$, respectively.
\end{definition}

Consider two admissible pairs $(i,y)$ and $(i',y')$ with $i\leqslant i'$ and $y\leqslant y'$. We compare the lines at the midpoint of the shorter interval $S_y$. The change of direction contributes a transverse error bounded by
\[
  |t-t_{\mathrm{mid}}|\,|\phi'(\xi_{i'})-\phi'(\xi_i)| \lesssim R^y R^{-i}=R^{y-i}.
\]
Translation between the midpoints at velocity $-\phi'(\xi_{i'})$ preserves this error. When $y-i\leqslant y'-i'$, the pair $(W_i^y,\theta_{i'})$ specifies $S_{y'}$ and locates the line to within $O(R^{y'-i'})$ at its midpoint. Conversely, when $y-i\geqslant y'-i'$, the pair $(W_{i'}^{y'},S_y)$ specifies $\theta_i$ and locates the line to within $O(R^{y-i})$ at the midpoint of $S_y$. In either direction there are $O(1)$ possible transverse intervals. Thus
\begin{align*}
  \HH_m(W_{i'}^{y'}\mid W_i^y,\theta_{i'})&=0,\quad y-i\leqslant y'-i',\\
  \HH_m(W_i^y\mid W_{i'}^{y'},S_y)&=0,\quad y-i\geqslant y'-i'.
\end{align*}

In particular, $W_{i'}^y$ determines $W_i^y$ and $W_i^y$ determines $W_i^{y'}$ at admissible scales. At fixed $y$ there are $O(R^{i'-i})$ finer directions, each with $O(R^{i'-i})$ possible transverse intervals. At fixed $i$ there are $O(R^{y'-y})$ choices of $S_y$ inside $S_{y'}$ and $O(R^{y'-y})$ transverse intervals per choice. Hence, whenever the corresponding parameters are admissible,
\[
  \HH_m(W_{i'}^y\mid W_i^y)\leqslant 2(i'-i),\quad
  \HH_m(W_i^y\mid W_i^{y'})\leqslant 2(y'-y).
\]
To compare arbitrary admissible pairs, first coarsen the angle to $\theta_{\min\{i,i'\}}$, then change the time interval and finally refine the angle. The chain rule gives
\[
  \HH_m(W_i^y\mid W_{i'}^{y'}) \leqslant 2(i-i')_++2(y'-y)_+ .
\]
The bound persists under further conditioning. Thus joint entropies of bounded-length tuples of $\Pi_a,\theta_a,S_y,W_i^y$ are uniformly Lipschitz on the grids, and the comparisons extend to real parameters by continuity.

The width of $W_v^{v+z}$ is $\sim L_z$ whenever $0\leqslant v\leqslant z$ and $v+z\leqslant1$. At this width the pairs $(\Pi_z,S_{v+z})$ and $(W_v^{v+z},\theta_z)$ determine one another. On the grid, $S_{v+z}$ fixes $t_z$ since $v+z\leqslant2z$, and $\theta_z$ fixes $\theta_v$. At the midpoint $t_{\mathrm{mid}}$ of $S_{v+z}$, \eqref{eq:axis} gives
\[
  \big|x_z+(t_z-t_{\mathrm{mid}})\phi'(\xi_z) -x-(t-t_{\mathrm{mid}})\phi'(\xi_v)\big| \lesssim_m R^{\eta_R} L_z+R^{v+z}R^{-v}.
\]
Both transverse grids have spacing $\sim R^z$. The $O_m(R^{\eta_R})$ choices in either direction contribute zero limiting entropy, and continuity gives the claim for real $v,z$.

The additional information about $\theta_z$ supplied by $\Pi_0$ is
\[
  J(v,z)=\MI(\theta_z;\Pi_0\mid W_v^{v+z}).
\]
By the equivalence above, $J(v,z)=\MI(\Pi_z;\Pi_0\mid W_v^{v+z})$. Since $(W_v^{v+z},\Pi_0)$ and $(\theta_v,\Pi_0)$ determine one another, $\HH(\theta_z\mid W_v^{v+z},\Pi_0)=A(z)-A(v)$. Thus
\begin{equation}\label{eq:J}
  \HH(\theta_z\mid W_v^{v+z})=A(z)-A(v)+J(v,z).
\end{equation}
In particular $J$ is Lipschitz and $J(v,v)=0$. If $v\leqslant z<z'\leqslant1-v$, then $W_v^{v+z}$ determines $W_v^{v+z'}$, and $(\Pi_0,W_v^{v+z'})$ determines $W_v^{v+z}$ since it specifies $\theta_v$. As $\theta_{z'}$ refines $\theta_z$, the chain rule gives
\begin{align*}
  J(v,z')&\geqslant\MI(\theta_z;\Pi_0\mid W_v^{v+z'})=\MI(\theta_z;W_v^{v+z}\mid W_v^{v+z'})+J(v,z) \geqslant J(v,z).
\end{align*}

\subsection{Maximizing the angular and time contributions}

Passing to the limit in the count \eqref{eq:descendants} gives $\HH(\theta_1\mid\theta_a)\leqslant\omega-sa$ for dyadic $a$ and hence, by continuity, for all $a\in[0,1]$. Fix $0\leqslant h\leqslant k$ with $h+k\leqslant1$. Since $A-\At$ is nondecreasing,
\[
  \At(1)-\At(k)\leqslant A(1)-A(k)=\HH(\theta_1\mid\theta_k,\Pi_0) \leqslant\omega-sk.
\]
Since $W_h^{h+k}$ specifies $\theta_h$, \eqref{eq:J} and nesting give
\begin{align*}
  A(1)-A(h)+J(h,k) &=A(1)-A(k)+\HH(\theta_k\mid W_h^{h+k})\\
  &\leqslant\HH(\theta_1\mid\theta_k)+\HH(\theta_k\mid\theta_h)\\
  &=\HH(\theta_1\mid\theta_h)\leqslant\omega-sh .
\end{align*}
Adding the two inequalities yields
\[
  s(h+k)-A(h)-\At(k)+J(h,k) \leqslant 2\omega-A(1)-\At(1)=2\kappa .
\]

To compare this bound with \eqref{eq:Q}, we introduce a common parameter in the angular and time estimates. For $0\leqslant\alpha\leqslant s$ let
\begin{equation}\label{eq:maxima}
  \begin{aligned}
    \mathcal D(\alpha)&= \max_{0\leqslant h\leqslant k,\,h+k\leqslant1} \big\{\alpha(h+k)-A(h)-\At(k)+J(h,k)\big\},\\
    \mathcal R(\alpha)&=\max_{0\leqslant y\leqslant1} \big\{Q(y)-(1-2\alpha)y\big\}.
  \end{aligned}
\end{equation}
The maxima exist by continuity. The angular bound above and the choice $y=1$ give
\begin{equation}\label{eq:convD}
  \mathcal D(s)\leqslant2\kappa,\quad Q(1)-1+2\alpha\leqslant\mathcal R(\alpha).
\end{equation}

\begin{proposition}\label{prop:comparison}
Let $0<\alpha<\min\{s,1/2\}$. Choose $(h,k)$ with $k$ largest among the maximizers for $\mathcal D(\alpha)$. Every maximizer $y$ for $\mathcal R(\alpha)$ satisfies $y\leqslant h+k$.
\end{proposition}

\begin{proof}[Proof of Theorem~\ref{thm:moments} from Proposition~\ref{prop:comparison}]
The functions in \eqref{eq:maxima} are convex and Lipschitz, being maxima of affine functions with bounded slopes. Let $(h,k)$ and $y$ be maximizers at $\alpha$. Then for any $\beta\in[0,s]$,
\[
  \mathcal D(\beta)-\mathcal D(\alpha)\geqslant(h+k)(\beta-\alpha),\quad \mathcal R(\beta)-\mathcal R(\alpha)\geqslant2y(\beta-\alpha).
\]
At a common point of differentiability $0<\alpha<\min\{s,1/2\}$, choose $k$ maximal. The one-sided difference quotients and Proposition~\ref{prop:comparison} give
\[
  \mathcal R'(\alpha)=2y\leqslant2(h+k)=2\mathcal D'(\alpha).
\]
Since $Q(0)=0$ and $Q(y)\leqslant y$, we have $\mathcal R(0)=0$. Taking $h=k=0$ gives $\mathcal D(0)\geqslant0$. Integrating on $[0,\alpha]$ for $0\leqslant\alpha\leqslant\min\{s,1/2\}$ and using convexity of $\mathcal D$ on $[0,s]$, we obtain
\begin{align*}
  Q(1)-1+2\alpha &\leqslant\mathcal R(\alpha)\leqslant2\big(\mathcal D(\alpha)-\mathcal D(0)\big)\leqslant\frac{2\alpha}{s}\big(\mathcal D(s)-\mathcal D(0)\big) \leqslant\frac{4\alpha}{s}\kappa ,
\end{align*}
by \eqref{eq:convD}. Taking $\alpha=\min\{s,1/2\}$ gives $2\alpha=\min\{2s,1\}$ and $4\alpha/s=q-2$, proving \eqref{eq:Q}. Substitution into \eqref{eq:objective} gives
\[
  \lim_{R\to\infty}\log_R\frac{\|F\|_{\ell^q(S)}^q}{\Sigma_R}
  \leqslant1-(q-2)\kappa+Q(1)\leqslant2-\min\{2s,1\},
\]
contrary to \eqref{eq:failure}. Thus \eqref{eq:target} holds. Section~\ref{sec:packets} now gives \eqref{eq:moments} for the normalized measure at every order $p\geqslant2$. Restoring the normalization contributes $c_s(\mu)^{p-2}$ since the moment has degree $p$ in $\mu$ and $\Sigma_R$ has degree two.

To obtain uniformity in $s$ at fixed $p$, round $s$ down to $s'$ on a finite grid of mesh at most $\eps/(2p)$ containing zero. Compact support gives $c_{s'}(\mu)\lesssim_\phi c_s(\mu)$. Since the gain in \eqref{eq:moments} is $p$-Lipschitz in $s$, the estimate at $s'$ with loss $R^{\eps/2}$ suffices.
\end{proof}

\section{Projection estimates at two scales}\label{sec:projection}

\subsection{Conditional mutual information of two refinements}

To prove Proposition~\ref{prop:comparison} in Section~\ref{sec:comparison}, we estimate the information shared by two refinements of a line. Fix $0\leqslant2h<y\leqslant1$ and $0<w\leqslant(y-2h)/2$. Shortening the time interval of $W_h^y$ gives $W_h^{y-w}$, while refining the direction gives $W_{h+w}^y$. Both have transverse width $\sim R^{y-h-w}$. To compare the refinements at intermediate scales, let
\[
  V(i,\sigma)=\MI(W_{h+i}^{y-\sigma};W_h^{y-w}\mid W_h^y),\quad i,\sigma\geqslant0,\ i+\sigma\leqslant w.
\]
Along $i+\sigma=z$ the transverse width is $\sim R^{y-h-z}$. Since $z\leqslant w$, the line comparison in Section~\ref{subsec:lines} gives
\[
  \HH(W_{h+i}^{y-\sigma}\mid W_h^{y-w},\theta_{h+i})=0 .
\]
At fixed $i$, $W_{h+i}^{y-w+i}$ determines $W_{h+i}^{y-\sigma}$ for every $0\leqslant\sigma\leqslant w-i$. The shortest interval $S_{y-w+i}$ therefore gives the smallest conditional entropy of a finer direction. For $0<i<w$ define
\begin{equation}\label{eq:angularrate}
  \eta(i)=\liminf_{d\to0^+} \frac{\HH(\theta_{h+i+d}\mid W_{h+i}^{y-w+i})}{d}.
\end{equation}
The quotient is continuous in $(i,d)$ for admissible $d>0$. We may therefore take the lower limit over positive rational $d$, so $\eta$ is measurable. Since $W_{h+i}^{y-w+i}$ specifies $\theta_{h+i}$, nesting gives $0\leqslant\eta(i)\leqslant1$.

We measure the time entropy by conditioning on the line at angular scale $h+w$. Let $L(d)=\HH(S_{y-d}\mid W_{h+w}^y),\ 0\leqslant d\leqslant w.$ We have $L(0)=0$ since $W_{h+w}^y$ specifies $S_y$. By nesting,
\[
  0\leqslant L(d')-L(d)=\HH(S_{y-d'}\mid S_{y-d},W_{h+w}^y) \leqslant d'-d,\quad 0\leqslant d<d'\leqslant w.
\]
To combine the two rates of growth, for $0<i,v<w$ let
\[
  \Phi(i,v)=\mathbf1_{\{\eta(i)L'(v)>0\}}\min\{1,\eta(i)+L'(v)\}.
\]
At each width $\sim R^{y-h-z}$ we take the essential supremum of $\Phi(i,v)$ along the diagonal $i+v=z$.

\begin{lemma}\label{lem:diag}
With $\eta$ as in \eqref{eq:angularrate}, we have
\[
  V(w,0)\geqslant\int_0^w\esssup_{0<i<z}\Phi(i,z-i)\,dz .
\]
\end{lemma}

\subsection{A local projection estimate}

Fix $i,\sigma\geqslant0$ and $\rho>0$ with $i+\sigma+\rho\leqslant w$. To isolate the common term in the increments of $V$ in $i$ and $\sigma$, let
\[
  Y_v=W_{h+i}^{y-\sigma-v},\quad 0\leqslant v\leqslant\rho,\quad Z=W_{h+i+\rho}^{y-\sigma}.
\]
Both $Y_\rho$ and $Z$ refine $Y_0$ to transverse width $\sim R^{y-\sigma-h-i-\rho}$. We compare the entropies
\[
  E(v)=\HH(Y_v\mid Y_0),\quad L_*(v)=\HH(Y_v\mid Z).
\]
Since $Z$ determines $Y_0$ and $Y_v$ becomes finer as $v$ increases, $E(v)-L_*(v)=\MI(Y_v;Z\mid Y_0)$ is nondecreasing. Both entropies are Lipschitz and vanish at zero.

Let $\Delta_1,\Delta_2$ be the forward differences of step $\rho$ in $i,\sigma$, respectively. Both $Z$ and $Y_\rho$ determine $Y_0$, which in turn determines $W_h^y$ and specifies $\theta_{h+i}$. Thus $(W_h^{y-w},Y_0)$ determines $Y_\rho$ by the comparison at the start of this section. By the chain rule,
\begin{align*}
  \Delta_1 V&=\MI(Z;W_h^{y-w}\mid Y_0) =\MI(Z;Y_\rho\mid Y_0)+\MI(Z;W_h^{y-w}\mid Y_\rho),\\
  \Delta_2 V&=\MI(Y_\rho;W_h^{y-w}\mid Y_0)=E(\rho).
\end{align*}
With $a(i,\sigma)=\MI(Z;Y_\rho\mid Y_0)=E(\rho)-L_*(\rho)$ and $B(i,\sigma)=\MI(Z;W_h^{y-w}\mid Y_\rho)$ for fixed $\rho$, we obtain
\begin{equation}\label{eq:diff}
  \Delta_1 V=a+B,\quad \Delta_2 V=a+L_*(\rho).
\end{equation}
To estimate $a$ by counting lines, we first compare $L_*$ with $L$. Since $y-\sigma-h-i-\rho\leqslant y-\sigma-h-i-v$, $(Z,S_{y-\sigma-v})$ determines $Y_v$ by Section~\ref{subsec:lines}, so
\[
  L_*(v)=\HH(S_{y-\sigma-v}\mid Z).
\]
If $0\leqslant v_1<v_2\leqslant\rho$, the interval $S_{y-\sigma-v_1}$ specifies $S_{y-\sigma}$. Since $y-h-w\leqslant y-\sigma-h-i-\rho$, the same comparison shows that $(W_{h+w}^y,S_{y-\sigma-v_1})$ determines $Z$. Consequently
\begin{align*}
  L_*(v_2)-L_*(v_1) &=\HH(S_{y-\sigma-v_2}\mid S_{y-\sigma-v_1},Z)\\
  &\geqslant\HH(S_{y-\sigma-v_2}\mid S_{y-\sigma-v_1},W_{h+w}^y)\\
  &=L(\sigma+v_2)-L(\sigma+v_1).
\end{align*}

\begin{lemma}\label{lem:localproj}
For every $i\in(0,w)$ and all $\sigma\geqslant0$, $\rho>0$ with $i+\sigma+\rho\leqslant w$,
\begin{equation}\label{eq:localproj}
  a(i,\sigma)\geqslant\int_\sigma^{\sigma+\rho}\Phi(i,v)\,dv .
\end{equation}
\end{lemma}

\begin{proof}
It suffices to prove $E'(v)-L_*'(v)\geqslant\Phi(i,\sigma+v)$ for almost every $v\in(0,\rho)$. Fix an interior point $v$ of differentiability of $E,L_*$ and $L(\sigma+\cdot)$. The comparison of $L_*$ with $L$, the monotonicity of $E-L_*$ and the Lipschitz bound in Section~\ref{subsec:lines} give
\[
  0\leqslant L'(\sigma+v)\leqslant L_*'(v)\leqslant E'(v)\leqslant2.
\]
By the definition of $\Phi$ we may assume $\eta(i)>0$ and $L'(\sigma+v)>0$, so $L_*'(v)>0$. Once $Y_v$ is fixed, prescribing $Z$ restricts $Y_{v+\eps}$ to cells whose centers lie in a strip around a line. We recover $E'(v)-L_*'(v)$ by counting the possible values of $Y_{v+\eps}$ before and after this restriction.

\smallskip\noindent\textup{(i)}\enspace\emph{From entropy to counts.} Let $\eps\to 0^+$ through powers of two with $v+\eps<\rho$. For each $\eps$ choose $m$ along the subsequence of Section~\ref{sec:paths} with $1/m\leqslant\eps^2$. Round $h,i,\sigma,v,\rho$ down and $y$ up to the grid, keeping $\eps$ exact. This rounding preserves $v+\eps<\rho$ and $2(h+i+\rho)\leqslant y-\sigma$ for sufficiently large $m$. Only the finite configurations use rounded parameters.

In \eqref{eq:uniform} let $X$ be $Y_{v+\eps}$ or $\theta_{h+i+\eps}$, and let $W$ consist of $Y_v$ and any subtuple of
\[
  (Y_{v+\eps},Z,Y_{v+d},\theta_{h+i+d}),\quad d\in[0,\eps]\cap m^{-1}\mathbb Z .
\]
Uniform Lipschitz bounds and convergence on finite dyadic nets give $|\HH_m(X\mid W)-\HH(X\mid W)|\leqslant\eps^2$ for large $m$, including rounding. Choose $R$ along the corresponding subsequence so that $\log R\geqslant\eps^{-2}$ and the errors in both \eqref{eq:uniform} and $\HH_R\to\HH_m$ are at most $\eps^2$ throughout this finite list. Thus
\[
  \max_{X,W}\max_{b\in\supp W}
  \big|\log_R\#\supp(X\mid W=b)-\HH(X\mid W)\big|\leqslant3\eps^2.
\]

Let $\delta\in[R^{-\eps},2R^{-\eps})$ be dyadic. Then $\delta\to 0^+$ and $\log_R(1/\delta)=\eps+O(\eps^2)$. The bound $\HH(X\mid W)\leqslant\HH(X\mid Y_v)\leqslant2\eps$ gives, uniformly in $b\in\supp W$,
\[
  \log_{1/\delta}\#\supp(X\mid W=b) =\frac{\HH(X\mid W)+O(\eps^2)}{\eps+O(\eps^2)} =\frac{\HH(X\mid W)}{\eps}+O(\eps).
\]
Let $F$ be an additional entry from the list. Subtracting the estimate conditioned on $(W,F)$ gives, for every $(b,c)\in\supp(W,F)$,
\begin{equation}\label{eq:supportratio}
  \log_{1/\delta} \frac{\#\supp(X\mid W=b)}{\#\supp(X\mid W=b,F=c)} =\frac{\MI(X;F\mid W)}{\eps}+O(\eps).
\end{equation}

Fix $y_0\in\supp Y_v$ and let $\mathcal P=\supp(Y_{v+\eps}\mid Y_v=y_0)$. Since $\HH(Y_{v+\eps}\mid Y_v)=E(v+\eps)-E(v)$ by nesting, $\log_{1/\delta}\#\mathcal P\to E'(v)$. Write $\mathcal P_z=\supp(Y_{v+\eps}\mid Y_v=y_0,Z=z)$ for $z\in\supp(Z\mid Y_v=y_0)$. Now $\HH(Y_{v+\eps}\mid Y_v,Z)=L_*(v+\eps)-L_*(v)$, so
\[
  \log_{1/\delta}\frac{\#\mathcal P}{\#\mathcal P_z} =\frac{\MI(Y_{v+\eps};Z\mid Y_v)}{\eps}+O(\eps) \to E'(v)-L_*'(v)
\]
uniformly in $y_0,z$.

\smallskip\noindent\textup{(ii)}\enspace\emph{Rescaling.} Let $t_c,x_c$ be the time and transverse midpoints of $y_0$. To normalize $y_0$ to bounded size independently of the grid, use the coordinates
\[
  \left(\frac{t-t_c}{R^{y-\sigma-v}},\ \frac{x+(t-t_c)\phi'(\xi_{h+i})-x_c}{R^{y-\sigma-v-h-i}}\right).
\]
Given $p\in\mathcal P$ with transverse and time midpoints $x_p,t_p$, let $c(p)$ be the image of $(x_p,t_p)$ under this map. The transverse displacement from $c(p)$ for a point of $p$ is
\[
  \frac{x+(t-t_p)\phi'(\xi_{h+i})-x_p}{R^{y-\sigma-v-h-i}}=O(\delta).
\]
Similarly $|t-t_p|\lesssim R^{y-\sigma-v-\eps}$, so the normalized time displacement is $O(\delta)$. Suppose $p\ne q$. The time coordinates of $c(p),c(q)$ are $\gtrsim\delta$ apart if $t_p\ne t_q$. Otherwise the transverse grid gives $|x_p-x_q|\gtrsim R^{y-\sigma-v-h-i-\eps}$. Thus $|c(p)-c(q)|\gtrsim\delta$ in either case.

For $p\in\mathcal P$ let $\Lambda(p)$ consist of the slopes
\[
  R^{h+i}\big(\phi'(\xi_{h+i})-\phi'(\xi_{h+i+\eps})\big)
\]
on paths with $Y_v=y_0$ and $Y_{v+\eps}=p$. Since $y_0$ specifies $\theta_{h+i}$, these slopes are bounded. If $\xi,\xi'$ are distinct centers at level $h+i+\eps$, curvature gives
\[
  R^{h+i}|\phi'(\xi)-\phi'(\xi')|\sim R^{h+i}|\xi-\xi'| \gtrsim R^{-\eps}\sim\delta .
\]
Thus the slopes are in one-to-one correspondence with the finer directions. Let $M=\min_{p\in\mathcal P}\#\Lambda(p)$. The uniform count for $\theta_{h+i+\eps}$ given $(Y_v,Y_{v+\eps})$ gives
\[
  \max_{p\in\mathcal P}\log_{1/\delta}\frac{\#\Lambda(p)}{M}\to 0 .
\]

\smallskip\noindent\textup{(iii)}\enspace\emph{Nonconcentration.} Let $B_r$ be a ball of radius $r$ and $I$ an interval of length $r$, where $\delta\leqslant r\leqslant1$. We count centers in $B_r$ and slopes in $I$ at the intermediate scale
\[
  d=m^{-1}\lfloor m\log_R(1/r)\rfloor,\quad 0\leqslant d\leqslant\eps .
\]
Then $r\leqslant R^{-d}$ and $d/\eps=\log_{1/\delta}(1/r)+O(\eps)$ uniformly in $r$, since $1/m\leqslant\eps^2$ and $\log_R(1/\delta)=\eps+O(\eps^2)$.

If $c(p)\in B_r$, every path with $Y_v=y_0$, $Y_{v+\eps}=p$ places the image of $\Pi_0$ in the concentric ball of radius $r+O(\delta)$. This ball meets $O(1)$ cells $Y_{v+d}$ since both grid spacings are $\sim R^{-d}$. Likewise, the centers $\xi_{h+i+\eps}$ corresponding to slopes in $I$ lie in $O(1)$ intervals $\theta_{h+i+d}$ since $|\phi'(\xi)-\phi'(\xi')|\sim|\xi-\xi'|$.

The following bounds on $\MI(X;F\mid W)$ in \eqref{eq:supportratio} apply to the centers and slopes, respectively, for every $\tau>0$ and all sufficiently small $\eps$. By nesting,
\begin{gather*}
  \MI(Y_{v+\eps};Y_{v+d}\mid Y_v) =E(v+d)-E(v)\geqslant d(E'(v)-\tau),\\
  \MI(\theta_{h+i+\eps};\theta_{h+i+d}\mid Y_v,Y_{v+\eps}) =\HH(\theta_{h+i+d}\mid Y_{v+\eps}) \geqslant d(\eta(i)-\tau).
\end{gather*}
The first inequality follows from differentiability at $v$. To see the second, note that $v+\eps<\rho$ and $i+\sigma+\rho\leqslant w$ imply $y-w+i\leqslant y-\sigma-v-\eps$. Thus $W_{h+i}^{y-w+i}$ determines $Y_{v+\eps}$, and we can apply \eqref{eq:angularrate} uniformly for $0<d\leqslant\eps$.

Applying \eqref{eq:supportratio} to these two triples $(X,F,W)$ with the bounds at $\tau/2$ gives
\[
  \frac{\#\supp(X\mid W=b,F=c)}{\#\supp(X\mid W=b)} \leqslant\delta^{-\tau/2-O(\eps)}
  \begin{cases}
    \delta^{dE'(v)/\eps},&X=Y_{v+\eps},\\
    \delta^{d\eta(i)/\eps},&X=\theta_{h+i+\eps},
  \end{cases}
\]
where $d/\eps\leqslant1$. As $\delta^{d/\eps}=r\delta^{O(\eps)}$, summing over the $O(1)$ intermediate values gives
\[
  \frac{\#\{p\in\mathcal P:c(p)\in B_r\}}{\#\mathcal P} \leqslant\delta^{-\tau}r^{E'(v)},\quad \frac{\#(\Lambda(p)\cap I)}{\#\Lambda(p)} \leqslant\delta^{-\tau}r^{\eta(i)}.
\]

\smallskip\noindent\textup{(iv)}\enspace\emph{Lower bound for the number of tubes.} By fixed translations and dilations in each coordinate we may assume $c(p)\in[0,1)^2$ and $\Lambda(p)\subset(-1,1)$, changing only the implied constants. Let $\mathcal D_\delta$ denote the half-open dyadic squares of side $\delta$ in $\R^2$ and let
\[
  \mathcal P'=\{p'\in\mathcal D_\delta:c(p)\in p' \text{ for some }p\in\mathcal P\}.
\]
In each $p'$ retain one center $(t_{p'},x_{p'})$ and one slope per occupied dyadic $\delta$-interval at that center. Each $Q\in\mathcal D_\delta$ determines a tube $T_Q$, the union of the lines $x=at+b$ with $(a,b)\in Q$. Let
\[
  \mathcal T(p')=\{T_Q:(a,x_{p'}-at_{p'})\in Q \text{ for some retained slope }a\}.
\]
Each $T_Q\in\mathcal T(p')$ meets $p'$ at $(t_{p'},x_{p'})$. Separation bounds the number of centers per square and the number of slopes per $\delta$-interval by $O(1)$. Since distinct retained slopes at $p'$ give distinct $Q$, for the center $c(p)$ chosen in $p'$ we have
\[
  \#\mathcal P'\sim\#\mathcal P,\quad
  \#\mathcal T(p')\gtrsim\#\Lambda(p)\geqslant M .
\]
Restrict the families $\mathcal T(p')$ to a common size comparable to $M$ and let $\mathcal T=\bigcup_{p'\in\mathcal P'}\mathcal T(p')$.

If $p'\cap B_r\ne\varnothing$, its chosen center lies in $B_{3r}$. Likewise, if $Q\cap B_r\ne\varnothing$ in the parameter plane, the retained slope lies in the first projection of $B_{3r}$. By \textup{(ii)} we have $\max_p\#\Lambda(p)\leqslant M\delta^{-\tau/2}$. Applying \textup{(iii)} with $\tau/2$ gives, for every ball $B_r$ with $\delta\leqslant r\leqslant1$,
\begin{gather*}
  \#\{p'\in\mathcal P':p'\cap B_r\ne\varnothing\} \lesssim\delta^{-\tau}r^{E'(v)}\#\mathcal P',\\
  \#\{T_Q\in\mathcal T(p'):Q\cap B_r\ne\varnothing\} \lesssim\delta^{-\tau}r^{\eta(i)}\#\mathcal T(p').
\end{gather*}

For $\zeta>0$, $\eta(i)\in(0,1]$ and $E'(v)\in(0,2]$, Ren and Wang \cite[Theorem~4.1]{RW} allow a nonconcentration constant $\delta^{-\beta}$ for some $\beta>0$ depending on these parameters. Taking $0<\tau<\beta$ gives $C\delta^{-\tau}\leqslant\delta^{-\beta}$ for small $\delta$. Thus $(\mathcal P',\mathcal T)$ is a nice configuration \cite[Definitions~2.2, 2.3 and~3.1]{RW}, and counting distinct parameter squares $Q$ gives
\[
  \#\mathcal T\gtrsim_{\zeta,\eta(i),E'(v)} M\delta^{-\min\{E'(v),\,(\eta(i)+E'(v))/2,\,1\}+\zeta}.
\]

\smallskip\noindent\textup{(v)}\enspace\emph{Upper bound for the number of tubes.} Fix $T_Q\in\mathcal T$ and choose a path giving rise to a retained line $x=at+b$ with $(a,b)\in Q$. Let $z$ be its value of $Z$. Since $\eps<\rho$, $z$ specifies $\theta_{h+i+\eps}$ and hence $a$. Thus $a\in\Lambda(p)$ for every $p\in\mathcal P_z$. We show that all these centers $c(p)=(t',x')$ lie within $O(\delta)$ of the chosen line.

Consider two paths with $Y_v=y_0$ and $Z=z$, starting at $(x,t)$ and $(\tilde x,\tilde t)$. Their transverse coordinates at the time midpoint specified by $z$ lie in the same interval, so
\[
  |x-\tilde x+(t-\tilde t)\phi'(\xi_{h+i+\rho})|
  \lesssim R^{y-\sigma-h-i-\rho}.
\]
To pass to the direction $\theta_{h+i+\eps}$, we use both the shorter time interval specified by $y_0$ and the nesting of the directions. These give
\[
  |t-\tilde t|\lesssim R^{y-\sigma-v},\quad
  |\phi'(\xi_{h+i+\rho})-\phi'(\xi_{h+i+\eps})|
  \lesssim R^{-h-i-\eps}.
\]
In the coordinates of \textup{(ii)}, the line through the image of $(x,t)$ with the slope corresponding to $\theta_{h+i+\eps}$ has intercept
\[
  \frac{x-x_c+(t-t_c)\phi'(\xi_{h+i+\eps})}
       {R^{y-\sigma-v-h-i}}.
\]
The two intercepts therefore differ by at most a constant times
\[
  \frac{R^{y-\sigma-h-i-\rho}
  +R^{y-\sigma-v}R^{-h-i-\eps}}
       {R^{y-\sigma-v-h-i}}
  =R^{v-\rho}+R^{-\eps}\lesssim\delta,
\]
since $v+\eps<\rho$. The fixed translations and dilations in \textup{(iv)} preserve this estimate up to a constant. By \textup{(ii)}, replacing each point by its cell center changes the intercept by $O(\delta)$. Taking the chosen path and a path through $p\in\mathcal P_z$ gives $|x'-at'-b|\lesssim\delta$.

Each tube thus contributes at least $\min_z\#\mathcal P_z$ pairs $(p,a)$ before restriction. Each pair occurs for only $O(1)$ tubes since $Q$ lies within $O(\delta)$ of $(a,x'-at')$. Double counting gives
\[
  (\#\mathcal T)\min_z\#\mathcal P_z
  \lesssim\sum_{p\in\mathcal P}\#\Lambda(p)
  \leqslant(\#\mathcal P)\max_{p\in\mathcal P}\#\Lambda(p).
\]
Dividing by $M\min_z\#\mathcal P_z$ and using the limits in \textup{(i)} and \textup{(ii)} gives
\[
  \limsup_{\eps\to 0^+}\log_{1/\delta}\frac{\#\mathcal T}{M} \leqslant E'(v)-L_*'(v).
\]

Comparing the bounds in \textup{(iv)} and \textup{(v)} and letting $\zeta\to 0^+$ gives
\[
  E'(v)-L_*'(v)\geqslant\min\{E'(v),(\eta(i)+E'(v))/2,1\}.
\]
As $L_*'(v)>0$, the first term cannot realize the minimum. If $E'(v)-L_*'(v)<1$, the middle term forces $E'(v)\geqslant\eta(i)+2L_*'(v)$. In either case the difference is at least $\min\{1,\eta(i)+L_*'(v)\}\geqslant\Phi(i,\sigma+v)$. Integration over $(0,\rho)$ proves \eqref{eq:localproj}.
\end{proof}

\subsection{Summation along diagonals}

\begin{proof}[Proof of Lemma~\ref{lem:diag}]
Fix $0<\rho<w/2$. To compare $a(z-k\rho,k\rho)$ with $a(z,0)$ along a diagonal, we use the monotonicity of the two remainders in \eqref{eq:diff}.

Since $Y_\rho$ and $Z$ have comparable widths, Section~\ref{subsec:lines} shows that, given $Y_\rho$, $Z$ and $\theta_{h+i+\rho}$ determine one another. Also $(W_h^{y-w},Y_\rho)$ and $(W_h^{y-w},\theta_{h+i})$ determine one another. Hence
\[
  B=\HH(\theta_{h+i+\rho}\mid Y_\rho) -\HH(\theta_{h+i+\rho}\mid W_h^{y-w},\theta_{h+i}).
\]
As $\sigma$ increases, $Y_\rho$ becomes finer while the second term stays fixed, so $\Delta_2 B\leqslant0$. Similarly,
\[
  \Delta_2 V-a=\HH(S_{y-\sigma-\rho}\mid W_{h+i+\rho}^{y-\sigma})
\]
is nonincreasing in $i$, since $W_{h+i+\rho}^{y-\sigma}$ becomes finer as $i$ increases. Commuting the differences in \eqref{eq:diff} gives, for $i+\sigma+2\rho\leqslant w$,
\begin{align*}
  a(i,\sigma+\rho)-a(i+\rho,\sigma) &=\Delta_1(\Delta_2 V-a)(i,\sigma)-\Delta_2 B(i,\sigma)\leqslant-\Delta_2 B(i,\sigma).
\end{align*}

For $0\leqslant z\leqslant w-\rho$ let
\[
  m_\rho(z)=\frac1\rho\max_{0\leqslant k\rho\leqslant z}a(z-k\rho,k\rho),
\]
where $k$ is an integer. The maximum is measurable by continuity of the entropies. Extend $m_\rho$ by zero outside $[0,w-\rho]$. Summing along the diagonal $i+\sigma=z$ gives
\[
  a(z-k\rho,k\rho)\leqslant a(z,0) +\sum_{b=0}^{k-1}(-\Delta_2 B)(z-(b+1)\rho,b\rho).
\]
Since $-\Delta_2 B\geqslant0$, we may extend the sum to all $b\geqslant0$ with $(b+1)\rho\leqslant z$ before taking the maximum over $k$. With $b$ fixed, the interval $(b+1)\rho\leqslant z\leqslant w-\rho$ becomes $0\leqslant i\leqslant w-(b+2)\rho$ under $i=z-(b+1)\rho$. Integration in $z$ therefore gives
\[
  \rho\int_0^w m_\rho(z)\,dz \leqslant \int_0^{w-\rho}\left[a(i,0)+ \sum_{b\geqslant0,\,i+(b+2)\rho\leqslant w} (-\Delta_2 B)(i,b\rho)\right]di .
\]
The inner sum telescopes to at most $B(i,0)$ since $B\geqslant0$. By \eqref{eq:diff}, $a+B=\Delta_1V$. As $i$ increases, $W_{h+i}^y$ becomes finer, so $V(i,0)$ is nonnegative and nondecreasing. Hence
\begin{align*}
  \rho\int_0^w m_\rho(z)\,dz &\leqslant\int_0^{w-\rho}\big(V(i+\rho,0)-V(i,0)\big)\,di\\
  &=\int_{w-\rho}^w V(i,0)\,di-\int_0^\rho V(i,0)\,di \leqslant\rho V(w,0).
\end{align*}

We recover the essential supremum by averaging over $[z,z+\rho]$. Fix $i,v>0$ with $z=i+v<w$ and let $k=\lfloor v/\rho\rfloor$. If $z+2\rho<w$, Lemma~\ref{lem:localproj} gives, for almost every $t\in[z,z+\rho]$,
\[
  m_\rho(t)\geqslant\frac1\rho \int_{k\rho}^{(k+1)\rho}\Phi(t-k\rho,b)\,db .
\]
Thus, with $x=t-k\rho$,
\[
  \frac1\rho\int_z^{z+\rho}m_\rho(t)\,dt \geqslant\frac1{\rho^2}\int_{z-k\rho}^{z-k\rho+\rho} \int_{k\rho}^{(k+1)\rho}\Phi(x,b)\,db\,dx .
\]
Since $0\leqslant v-k\rho<\rho$, the square on the right lies in $B((i,v),3\rho)$. At every Lebesgue point $(i,v)$ of $\Phi$ its average therefore tends to $\Phi(i,v)$ as $\rho\to 0^+$.

Let $\rho\to 0^+$ through the values $2^{-N}w$, $N\geqslant2$. By Fubini's theorem in $(i,z)$,
\[
  \esssup_{0<i<z}\Phi(i,z-i) \leqslant\liminf_{\rho\to 0^+}\frac1\rho\int_z^{z+\rho}m_\rho(t)\,dt\text{ for almost every }z\in(0,w).
\]
The left side is measurable by integrating $\mathbf1_{\{\Phi(i,z-i)>c\}}$ in $i$ for rational $c$. Averaging translates of the nonnegative function $m_\rho$ preserves its integral over $\R$, so Fatou's lemma gives
\[
  \int_0^w\esssup_{0<i<z}\Phi(i,z-i)\,dz \leqslant\liminf_{\rho\to 0^+}\int_{\R}m_\rho(t)\,dt\leqslant V(w,0).\qedhere
\]
\end{proof}

\section{Addition on initial intervals}\label{sec:addition}

\subsection{A functional form of Macbeath's theorem}

Only decompositions $z=i+v$ with $\eta(i)L'(v)>0$ contribute in Lemma~\ref{lem:diag}. To integrate the essential supremum using averages on initial intervals, we use a functional form of Macbeath's theorem.

\begin{lemma}\label{lem:addition}
Let $T>0$ and $\alpha_1,\alpha_2>0$ with $\alpha_1+\alpha_2\leqslant1$. Let $f_1,f_2,H:(0,T)\to[0,1]$ be measurable. Suppose $\int_0^h f_i(x)\,dx\geqslant\alpha_i h$ for $0<h\leqslant T$ and $i=1,2$. If
\begin{equation}\label{addition:pair}
  H(x+y)\geqslant\min\{1,f_1(x)+f_2(y)\}
\end{equation}
for almost every pair $x,y>0$ with $x+y<T$ and $f_1(x)f_2(y)>0$, then
\[
  \int_0^T H(z)\,dz\geqslant T(\alpha_1+\alpha_2).
\]
\end{lemma}

\begin{proof}
Fix $0<\varepsilon_0<\min\{\alpha_1,\alpha_2\}$. To apply Macbeath's lemma we replace each $f_i$ by an open set whose density on $(0,h)$ is at least $\alpha_i-\varepsilon_0$ for every $0<h\leqslant T$. We first restrict to compact sets of Lebesgue points so that \eqref{addition:pair} controls the resulting sumset.

Let $J_n=(2^{-n-1}T,2^{-n}T)$ for $n\geqslant0$. By Lusin's theorem and inner regularity, choose a compact set $K_{i,n}\subset J_n$ of Lebesgue points of $f_i$ where $f_i>0$, such that $f_i$ is continuous on $K_{i,n}$ and $\int_{J_n\setminus K_{i,n}} f_i\leqslant\varepsilon_0 2^{-n-2}T$. Let
\[
  K_i=\{0\}\cup\bigcup_{n\geqslant0}K_{i,n},\quad f_i(0)=\lim_{r\to 0^+}\esssup_{0<x<r}f_i(x)\geqslant\alpha_i .
\]
Then $K_i$ is compact and $f_i$ is upper semicontinuous on $K_i$, since each Lebesgue value in $(0,r)$ is bounded by the essential supremum there. If $2^{-k-1}T<h\leqslant2^{-k}T$, then
\[
  \int_{K_i\cap(0,h)} f_i\geqslant\int_0^h f_i-\varepsilon_0 T\sum_{n\geqslant k}2^{-n-2} \geqslant(\alpha_i-\varepsilon_0)h .
\]

With the convention that an empty maximum is zero, let
\[
  G(z)=\max_{x\in K_1,\,y\in K_2,\,x+y=z} \min\{1,f_1(x)+f_2(y)\},\quad 0\leqslant z\leqslant2T.
\]
Each set $\{G\geqslant c\}$ with $c>0$ is the image of a compact subset of $K_1\times K_2$ under addition, so $G$ is upper semicontinuous. We claim that $G\leqslant H$ almost everywhere on $(0,T)$.

By Fubini's theorem, for almost every $z\in(0,T)$, \eqref{addition:pair} holds at $(v,z-v)$ for almost every $0<v<z$ with $f_1(v)f_2(z-v)>0$. Fix such a $z$ and a decomposition $z=x+y$ into positive Lebesgue points with $f_1(x)f_2(y)>0$. For $0<\eps<\min\{f_1(x),f_2(y)\}$, the set
\[
  \{v\in(0,z): f_1(v)>f_1(x)-\eps,\ f_2(z-v)>f_2(y)-\eps\}
\]
has density one at $x$. Hence $H(z)\geqslant\min\{1,f_1(x)+f_2(y)-2\eps\}$. Letting $\eps\to 0^+$ gives the bound simultaneously for all such decompositions.

To handle $x=0$, choose Lebesgue points $x_j\to0^+$ of $f_1$ with $f_1(x_j)>0$ and $f_1(x_j)\to f_1(0)$. Extend $H$ by zero. Since $\|H(x_j+\cdot)-H\|_1\to0$, along a subsequence we have for almost every $y\in K_2\cap(0,T)$
\[
  H(y)=\lim_{j\to\infty}H(x_j+y)
  \geqslant\lim_{j\to\infty}\min\{1,f_1(x_j)+f_2(y)\}
  =\min\{1,f_1(0)+f_2(y)\}.
\]
Here $x_j+y<T$ for large $j$. Interchanging the indices proves the claim.

To pass from the functions on $K_i$ to open sets, let $\delta>0$ satisfy $T/\delta\in\mathbb N$ and let $I_j=[j\delta,(j+1)\delta]$ for integers $0\leqslant j<T/\delta$. Let
\[
  m_{ij}=\max_{x\in K_i\cap I_j} f_i(x),\quad E_i=\bigcup_j(j\delta,(j+m_{ij})\delta).
\]
For $0\leqslant \ell\leqslant\delta$ we have
\[
  |E_i\cap(j\delta,j\delta+\ell)|=\min\{m_{ij}\delta,\ell\} \geqslant m_{ij}\ell\geqslant\int_{K_i\cap(j\delta,j\delta+\ell)}f_i .
\]
Summing up to $h$ gives $|E_i\cap(0,h)|\geqslant(\alpha_i-\varepsilon_0)h$. Since $m_{i0}\geqslant\alpha_i$, both open sets contain $(0,\delta\min\{\alpha_1,\alpha_2\})$. Macbeath's lemma \cite[Lemma~5]{Macbeath} gives
\[
  |(E_1+E_2)\cap(0,T)|\geqslant T(\alpha_1+\alpha_2-2\varepsilon_0).
\]

If $z\in(E_1+E_2)\cap I_k$ comes from $I_j,I_\ell$, then $0<z/\delta-j-\ell<m_{1j}+m_{2\ell}$. Let $x\in K_1\cap I_j$ and $y\in K_2\cap I_\ell$ attain the two maxima. Then $|x+y-z|\leqslant2\delta$ and
\[
  z/\delta-\lfloor z/\delta\rfloor\leqslant\min\{1,m_{1j}+m_{2\ell}\}\leqslant G(x+y).
\]
The bound $|x+y-v|\leqslant3\delta$ holds for every $v\in I_k$. The fractional part above is $(z-k\delta)/\delta$ in the interior of $I_k$. Thus, up to endpoints, all such $z$ lie in an initial subinterval of $I_k$, and
\[
  \frac{|(E_1+E_2)\cap I_k|}{\delta} \leqslant\max_{0\leqslant t\leqslant2T,\,|t-v|\leqslant3\delta}G(t),\quad v\in I_k.
\]
Integrating in $v$ and summing over $k$ gives
\[
  T(\alpha_1+\alpha_2-2\varepsilon_0) \leqslant\int_0^T\max_{0\leqslant t\leqslant2T,\,|t-v|\leqslant3\delta}G(t)\,dv \to\int_0^T G(v)\,dv\leqslant\int_0^T H(v)\,dv
\]
as $\delta\to 0^+$, by upper semicontinuity and dominated convergence. Letting $\varepsilon_0\to 0^+$ proves the lemma.
\end{proof}

\subsection{An integral bound for conditional mutual information}

Under the hypotheses below, Lemmas~\ref{lem:diag} and~\ref{lem:addition} give $w-V(w,0)\leqslant\alpha w$. The scale comparison requires retaining the excess of $\int_0^d\eta(i)\,di$ over $\alpha d$ on each initial interval.

\begin{lemma}\label{lem:convex}
With the notation of Lemma~\ref{lem:diag}, suppose $0<\alpha<1/2$ and
\[
  \int_0^d\eta(i)\,di\geqslant\alpha d,\quad L(d)\geqslant(1-2\alpha)d,\quad 0<d\leqslant w.
\]
Then
\begin{equation}\label{eq:convex}
  w-V(w,0)\leqslant\max_{0\leqslant d\leqslant w} \left\{2\alpha d-\int_0^d\eta(i)\,di\right\}.
\end{equation}
\end{lemma}

\begin{proof}
By Lemma~\ref{lem:diag},
\[
  V(w,0)\geqslant\int_0^w g(z)\,dz,\quad g(z)=\esssup_{0<i<z}\Phi(i,z-i).
\]
For $f\in\{\eta,g\}$ let
\[
  M_f(t)=\max_{0\leqslant d\leqslant w}\left\{td-\int_0^d f(z)\,dz\right\}.
\]
Since $g\leqslant1$, we have $w-V(w,0)\leqslant w-\int_0^w g=M_g(1)$. As in Section~\ref{sec:proof}, we prove $M_g(1)\leqslant M_\eta(2\alpha)$ by comparing the maximizing scales.

Fix $\alpha\leqslant t\leqslant2\alpha$ and let $d$ be any maximizer for $M_\eta(t)$. Comparison with $d+x$ gives
\[
  \int_0^x\eta(d+i)\,di\geqslant tx,\quad 0<x\leqslant w-d .
\]
Also $\int_0^x L'(v)\,dv=L(x)\geqslant(1-2\alpha)x$. By Fubini's theorem and the definition of $\Phi$, for almost every $i,v>0$ with $i+v<x$ and $\eta(d+i)L'(v)>0$ we have
\[
  g(d+i+v)\geqslant\min\{1,\eta(d+i)+L'(v)\}.
\]
Since $t+1-2\alpha\leqslant1$, Lemma~\ref{lem:addition} gives
\[
  \int_d^{d+x}g(z)\,dz\geqslant(1-2\alpha+t)x,\quad 0<x\leqslant w-d .
\]
Moving from $d$ to $d+x$ changes the expression in $M_g(1-2\alpha+t)$ by $(1-2\alpha+t)x-\int_d^{d+x}g(z)\,dz\leqslant0$. Hence some maximizer lies in $[0,d]$.

The functions $M_f$ are convex and $w$-Lipschitz. Their derivatives equal the maximizing scales wherever they exist. Hence
\[
  M_{g}'(1-2\alpha+t)\leqslant M_\eta'(t)\text{ for almost every }t\in(\alpha,2\alpha).
\]
At $t=\alpha$ we may take $d=0$ by hypothesis, so $M_{g}(1-\alpha)=M_\eta(\alpha)=0$. Integrating, we obtain
\[
  M_{g}(1)=\int_\alpha^{2\alpha} M_{g}'(1-2\alpha+t)\,dt \leqslant\int_\alpha^{2\alpha}M_\eta'(t)\,dt=M_\eta(2\alpha). \qedhere
\]
\end{proof}

\section{Comparison of angular and time scales}\label{sec:comparison}

Let $\alpha$, $(h,k)$ and $y$ be as in Proposition~\ref{prop:comparison}. Suppose, contrary to the proposition, that $y>h+k$. By \eqref{eq:maxima}, maximality of $y$ gives
\begin{equation}\label{eq:strict}
  Q(y)-Q(v)\geqslant(1-2\alpha)(y-v),\quad 0\leqslant v\leqslant y.
\end{equation}
The pair $(h,y-h)$ is admissible for $\mathcal D(\alpha)$. Since $y-h>k$, it cannot be a maximizer by the choice of $k$. Thus
\begin{equation}\label{eq:comparison}
  \At(y-h)-\At(k)-J(h,y-h)+J(h,k)>\alpha(y-h-k).
\end{equation}
We will prove the reverse inequality.

\subsection{Time and direction on a common interval}

We split the increment in \eqref{eq:comparison} at a scale $u$. Monotonicity gives $J(h,u)\geqslant J(h,k)$ for $u\geqslant k$, while $W_{y-u}^y$ is defined for $2(y-u)\leqslant y$. We therefore let
\[
  u=\max\{k,y/2\},\quad w=y-h-u.
\]
Then $0<w\leqslant(y-2h)/2$ and $h+w=y-u\leqslant u$. The two refinements of $W_h^y$ in Section~\ref{sec:projection} have width $\sim R^u$ and conditional mutual information
\[
  V(w,0)=\MI(W_{y-u}^y;W_h^{h+u}\mid W_h^y).
\]

By the equivalence preceding \eqref{eq:J}, $(\Pi_u,S_y)$ determines $W_{y-u}^y$. Since $\Pi_{y/2}$ specifies $S_y$ and $y/2\leqslant u$, the time entropy in Lemma~\ref{lem:convex} satisfies
\begin{align*}
  L(d)&=\HH(S_{y-d}\mid W_{y-u}^y) \geqslant\HH(S_{y-d}\mid\Pi_{y/2},\Pi_u)\\
  &=\HH(S_{y-d}\mid\Pi_{y/2}) \geqslant Q(y)-Q(y-d)\geqslant(1-2\alpha)d,\quad 0\leqslant d\leqslant w,
\end{align*}
by \eqref{eq:markov}, \eqref{eq:time} and \eqref{eq:strict}.

To bound $V(w,0)$, we use the same equivalence to obtain $V(w,0)\leqslant\MI(\Pi_u;W_h^{h+u}\mid W_h^y)$ since $W_h^y$ specifies $S_y$. Now $W_h^{h+u}$ determines $W_h^y$, and $(\Pi_0,W_h^y)$ determines $W_h^{h+u}$. The chain rule and the vertex representation of $J$ give
\begin{align*}
  V(w,0)+J(h,u) &\leqslant\MI(\Pi_u;W_h^{h+u}\mid W_h^y)+\MI(\Pi_u;\Pi_0\mid W_h^{h+u})=\MI(\Pi_u;\Pi_0\mid W_h^y).
\end{align*}
Adjoining $\Pi_{y-h}$ isolates the term $J(h,y-h)$ in \eqref{eq:comparison}. Since $W_h^y$ determines $S_y$,
\begin{align*}
  \MI(\Pi_u;\Pi_0\mid W_h^y) &\leqslant\MI(\Pi_{y-h},\Pi_u;\Pi_0\mid W_h^y)\\
  &=J(h,y-h)+\MI(\Pi_u;\Pi_0\mid\Pi_{y-h},W_h^y)\\
  &\leqslant J(h,y-h)+\HH(\Pi_u\mid\Pi_{y-h},S_y).
\end{align*}
Since $S_y$ specifies $S_{2u}$, \eqref{eq:fixedtime} bounds the last entropy by $w-\At(y-h)+\At(u)$. Rearranging gives
\begin{equation}\label{eq:upperV}
  \At(y-h)-\At(u)-J(h,y-h)+J(h,u)\leqslant w-V(w,0).
\end{equation}

\subsection{The angular contribution}

To apply Lemma~\ref{lem:convex} to \eqref{eq:upperV}, it remains to bound the integral of $\eta$ on each initial interval. If $h<t<h+w$, then $t<y-u\leqslant u$ and $W_t^{y-w+(t-h)}=W_t^{t+u}$. Conditioning also on $\Pi_0$ gives, for $0<\eps\leqslant1-t$,
\[
  \HH(\theta_{t+\eps}\mid W_t^{t+u})
  \geqslant\HH(\theta_{t+\eps}\mid\Pi_0,\theta_t)
  =A(t+\eps)-A(t).
\]
If $t<k$, a decrease in $J(\cdot,k)$ gives an additional gain. Since $t<y-u\leqslant1-k$, we may take $0<\eps\leqslant\min\{k,1-k\}-t$. Both $W_t^{t+k}$ and $W_{t+\eps}^{t+\eps+k}$ have transverse width $\sim R^k$. By Section~\ref{subsec:lines}, $(W_t^{t+k},\theta_{t+\eps})$ determines $W_{t+\eps}^{t+\eps+k}$. Since $u\geqslant k$ and $\theta_k$ specifies $\theta_{t+\eps}$, the chain rule and \eqref{eq:J} give
\begin{align*}
  \HH(\theta_{t+\eps}\mid W_t^{t+u}) &\geqslant\HH(\theta_{t+\eps}\mid W_t^{t+k})\\
  &=\HH(\theta_k\mid W_t^{t+k}) -\HH(\theta_k\mid W_t^{t+k},\theta_{t+\eps})\\
  &\geqslant\HH(\theta_k\mid W_t^{t+k}) -\HH(\theta_k\mid W_{t+\eps}^{t+\eps+k})\\
  &=A(t+\eps)-A(t)+J(t,k)-J(t+\eps,k).
\end{align*}
Dividing both bounds by $\eps$ and taking the lower limit as $\eps\to 0^+$ in \eqref{eq:angularrate}, we obtain for almost every $t\in(h,h+w)$
\[
  \eta(t-h)\geqslant
  \begin{cases}
    A'(t)-\partial_1 J(t,k),& t<k,\\
    A'(t),& t>k.
  \end{cases}
\]
For $0\leqslant d\leqslant w$ let $r=\min\{h+d,k\}$ and $v=\max\{h+d,k\}$. Integrating over $(h,r)$ and $(r,h+d)$ and using $A(h+d)-A(r)=A(v)-A(k)$, we obtain by absolute continuity
\[
  \int_0^d\eta(i)\,di \geqslant A(r)-A(h)+J(h,k)-J(r,k)+A(v)-A(k).
\]
Both $(r,k)$ and $(h,v)$ are admissible in \eqref{eq:maxima} since $r\leqslant h+w\leqslant1-k$ and $v\leqslant u\leqslant y-h$. Comparing $(h,k)$ with $(r,k)$ gives $A(r)-A(h)+J(h,k)-J(r,k)\geqslant\alpha(r-h)$. Thus by monotonicity of $A-\At$,
\begin{equation}\label{eq:first}
  \int_0^d\eta(i)\,di\geqslant\alpha(r-h)+\At(v)-\At(k).
\end{equation}
Comparison with $(h,v)$ and monotonicity of $J(h,\cdot)$ give
\[
  \At(v)-\At(k)\geqslant\alpha(v-k)+J(h,v)-J(h,k)\geqslant\alpha(v-k).
\]
Since $r+v=h+k+d$, we obtain $\int_0^d\eta(i)\,di\geqslant\alpha d$ for every $d\in[0,w]$. Together with $L(d)\geqslant(1-2\alpha)d$, this verifies both hypotheses of Lemma~\ref{lem:convex}.

\subsection{Proof of the scale comparison}

By \eqref{eq:upperV} and $J(h,u)\geqslant J(h,k)$,
\begin{equation}\label{eq:long}
  \At(y-h)-\At(k)-J(h,y-h)+J(h,k) \leqslant \At(u)-\At(k)+w-V(w,0).
\end{equation}
We first show that
\begin{equation}\label{eq:middle}
  \At(u)-\At(v)\leqslant2\alpha(u-v),\quad k\leqslant v\leqslant u .
\end{equation}
This is immediate for $u=k$. If $u>k$, then $2u=y$, so \eqref{eq:Qincrement} and \eqref{eq:strict} give
\[
  \At(u)-\At(v)\leqslant u-v-\tfrac12\big(Q(y)-Q(2v)\big) \leqslant u-v-(1-2\alpha)(u-v).
\]
When $u>k$, combining \eqref{eq:middle} at $v=k$ with $w-V(w,0)\leqslant\alpha w$ gives $\alpha w+2\alpha(u-k)$, exceeding the required bound $\alpha(w+u-k)$ by $\alpha(u-k)$. We therefore use \eqref{eq:convex}.

Fix $d\in[0,w]$ and take $r,v$ as above. By \eqref{eq:first} and \eqref{eq:middle},
\begin{align*}
  \At(u)-\At(k)+2\alpha d-\int_0^d\eta(i)\,di &\leqslant\At(u)-\At(v)+\alpha(r-h)+2\alpha(v-k)\\
  &\leqslant\alpha(r-h)+2\alpha(u-k).
\end{align*}
Finally, $u=\max\{k,h+w\}$ and $r\leqslant\min\{k,h+w\}$ imply $r+u\leqslant k+h+w$. Hence
\[
  \alpha(r-h)+2\alpha(u-k) \leqslant\alpha(w+u-k)=\alpha(y-h-k).
\]
Maximizing over $d$ and using \eqref{eq:convex} in \eqref{eq:long} contradicts \eqref{eq:comparison}, proving Proposition~\ref{prop:comparison}.\qed

\section{Sharpness and triple sums}\label{sec:consequences}

Both the sharpness examples and the estimates for triple sums rely on a Fourier bound for the mass of close pairs. For a finite positive measure $\sigma$ on $\R^D$, $L,R>0$ and $w\in\R^D$, we have
\begin{equation}\label{eq:positive}
  (\sigma\times\sigma)\{(x,y):|x-y-w|\leqslant L/R\} \lesssim_{D,L} R^{-D}\int_{B(0,R)}|\widehat\sigma(\xi)|^2\,d\xi .
\end{equation}
Choose a nonnegative even $\rho\in C_c^\infty(B(0,1/2))$ of integral one. By rescaling we may assume $\widehat\rho\geqslant1/2$ on $B(0,L)$ since $\widehat\rho(0)=1$. Then $\psi=\rho*\rho$ is supported in the unit ball and $\mathbf1_{B(0,L)}\leqslant4\widehat\rho^{\,2}=4\widehat\psi$. Integrating at $R(x-y-w)$ gives
\[
  \iint\widehat\psi(R(x-y-w))\,d\sigma(x)\,d\sigma(y) =R^{-D}\int\psi(\xi/R)e^{2\pi i w\cdot\xi} |\widehat\sigma(\xi)|^2\,d\xi .
\]
The translation contributes only a phase, so \eqref{eq:positive} holds uniformly in $w$.

\subsection{Equally spaced parameters}

Let $M=\lfloor R^s\rfloor$, $A=\mathbb Z\cap[-M/2,M/2)$ and let $J_j$ be the interval of length $c/R$ centered at $j/M$ for $j\in A$, with $c>0$ sufficiently small in terms of $\phi$. Let $\mu_R$ be the probability measure on $\Gamma$ with first marginal
\[
  d\nu(v)=\frac{R}{cM}\sum_{j\in A}\mathbf1_{J_j}(v)\,dv .
\]
An interval $I$ of length $0<r\leqslant1$ meets $O(1+Mr)$ of the $J_j$. Since $\min\{1,Rr\}\leqslant(Rr)^s$ and $M\sim R^s$,
\[
  \nu(I)\lesssim_c (M^{-1}+r)\min\{1,Rr\} \lesssim R^{-s}(Rr)^s+r\lesssim r^s .
\]
Thus $c_s(\mu_R)\lesssim_\phi1$.

To obtain $R^{2-qs/2}$, count pairs on the same arc. Since $\operatorname{diam}\Gamma_{J_j}\leqslant R^{-1}$, \eqref{eq:positive} with $w=0$ gives
\[
  R^{-2}\int_{B(0,R)}|\widehat{\mu_R}|^2 \gtrsim\sum_{j\in A}\mu_R(\Gamma_{J_j})^2=M^{-1}.
\]
By H\"older's inequality, $\int_{B(0,R)}|\widehat{\mu_R}|^q\gtrsim_q R^2 M^{-q/2} \geqslant R^{2-qs/2}$ for $q\geqslant2$.

The remaining powers arise from frequencies with integral phase at every $j/M$. Let $\xi_0=(aM,bM^2)\in B(0,R/2)$ with $a,b\in\mathbb Z$, taking $b=0$ unless $\phi(v)=v^2$. For $\xi\in B(\xi_0,c)$ and $v\in J_j$,
\[
  |\xi_1v+\xi_2\phi(v)-aj-bj^2| \lesssim_\phi|\xi-\xi_0|+|\xi_0|\,|v-j/M|\lesssim_\phi c .
\]
Hence $\operatorname{Re}\widehat{\mu_R}\geqslant1/2$ on each of these disjoint balls $B(\xi_0,c)\subset B(0,R)$. Taking $b=0$ gives $\gtrsim R/M\geqslant R^{1-s}$ such balls. Together with the preceding estimate this yields
\[
  \int_{B(0,R)}|\widehat{\mu_R}|^q \gtrsim_{q,\phi} R^{\max\{2-qs/2,\,1-s\}} .
\]
This exponent dominates $2-3s$ whenever $q\leqslant6$ or $s\geqslant1/2$. On the parabola with $s\leqslant1/2$ we have $M^2\leqslant R$, so allowing both indices gives $\gtrsim(R/M)(R/M^2)\geqslant R^{2-3s}$ balls. This proves sharpness in the ranges stated after \eqref{eq:powers} and, in particular, the lower bound in Theorem~\ref{thm:main}.

On the parabola let $0<s\leqslant1/2$. Since $B(0,M/4)\cap\mathbb Z^3\subset A^3$, Blomer and Br\"udern \cite[Theorem~1]{BB} with $k=2$ give
\[
  \#\Big\{(j,\ell)\in A^3\times A^3:
  \sum_{i=1}^3(j_i,j_i^2)=\sum_{i=1}^3(\ell_i,\ell_i^2)\Big\}
  \gtrsim M^3\log M .
\]
Each coincidence contributes mass $M^{-6}$ to pairs of triple sums at distance $O(R^{-1})$. Applying \eqref{eq:positive} to $\mu_R^{*3}$ gives
\[
  \int_{B(0,R)}|\widehat{\mu_R}|^6 \gtrsim R^2 M^{-3}\log M\gtrsim_s R^{2-3s}\log R
\]
for all sufficiently large $R$.

\subsection{Triple sums}

\begin{proof}[Proof of Corollary~\ref{cor:sum}]
For \textup{(\ref{it:energy})}, let $0<t<t+\eps<\min\{3s,1+s\}$. By \eqref{eq:positive} and \eqref{eq:main}, for $j\geqslant1$,
\[
  (\mu^{*3}\times\mu^{*3})\{|x-y|\leqslant2^{-j}\} \lesssim 2^{-2j}\int_{B(0,2^j)}|\widehat\mu|^6 \lesssim_{\eps,\phi}2^{-j(\min\{3s,1+s\}-\eps)}c_s(\mu)^5\|\mu\| .
\]
The diagonal is therefore null for $\mu^{*3}\times\mu^{*3}$. Since $t+\eps<\min\{3s,1+s\}$, summing over dyadic annuli gives
\[
  I_t(\mu^{*3})\leqslant 2^t\|\mu\|^6+
  \sum_{j\geqslant1}2^{(j+1)t}(\mu^{*3}\times\mu^{*3})\{|x-y|\leqslant2^{-j}\}<\infty.
\]

For \textup{(\ref{it:dimension})}, let $0<s'<s$. Compact approximation and Frostman's lemma give an $s'$-Frostman probability measure on a compact $K\subset E$. Its triple convolution is supported on $K+K+K$, so \textup{(\ref{it:energy})} and the energy criterion give
\[
  \dim_{\mathrm H}(E+E+E)\geqslant\dim_{\mathrm H}(K+K+K) \geqslant\min\{3s',1+s'\}.
\]
Let $s'\to s^-$. The case $s=0$ is immediate.
\end{proof}

\section{Approximate additive energy}\label{sec:energy}

Let $P$ be a finite set in Euclidean space. Fix $C_*>0$ and write
\[
  \mathbb E_{3,\delta}(P)= \#\{(p_1,\ldots,p_6)\in P^6: |p_1+p_2+p_3-p_4-p_5-p_6|\leqslant C_*\delta\}.
\]
We identify $\Gamma\times[0,1]^0$ with $\Gamma$.

\begin{corollary}\label{cor:energy}
Let $e\in\{0,1\}$, $0\leqslant s\leqslant1$, $d=s+e$ and $0<\delta\leqslant1$. Suppose that a finite set $P\subset\Gamma\times[0,1]^e$ satisfies $\#(P\cap B(x,r))\leqslant C(r/\delta)^d$ for some $C>0$ and all $x\in\R^{2+e}$ and $\delta\leqslant r\leqslant2$. Then for every $\eps>0$,
\begin{equation}\label{eq:discrete}
  \mathbb E_{3,\delta}(P) \lesssim_{\eps,\phi,C_*} C^5(\#P)\,\delta^{-4d+\min\{2s,1\}-\eps}.
\end{equation}
\end{corollary}

\begin{proof}
Covering $\Gamma\times[0,1]^e$ by $O_\phi(1)$ balls of radius two gives $\#P\lesssim_\phi C\delta^{-d}$. If $\delta>1/2$, this bound and $\mathbb E_{3,\delta}(P)\leqslant(\#P)^6$ give \eqref{eq:discrete}.

Let $\delta\leqslant1/2$. For $I\in\mathcal I_{\delta^{-1}}$ let $P_I=\{p=(v_p,\phi(v_p),z_p)\in P:v_p\in I\}$ and let $\sigma_I$ be the probability measure on $\Gamma_I$ with uniform first marginal on $I$. To apply \eqref{eq:positive}, we spread the mass at each $p\in P_I$ over $\Gamma_I\times(z_p+[0,\delta]^e)$. Let
\[
  g_I(z)=\delta^{-e}\sum_{p\in P_I}\mathbf1_{z_p+[0,\delta]^e}(z), \quad \nu=\sum_I\sigma_I\otimes(g_I\,dz).
\]
When $e=0$, integration on $\R^0$ means evaluation at zero and $g_I=\#P_I$. In both cases
\[
  \widehat\nu(\xi,\tau)=\widehat{\mu_\tau}(\xi),\quad \mu_\tau=\sum_I\widehat g_I(\tau)\sigma_I,\quad \tau\in\R^e .
\]

Each point moves by $O_\phi(\delta)$, so every counted sextuple contributes unit mass to pairs of triple sums at distance $O_{\phi,C_*}(\delta)$. Applying \eqref{eq:positive} to $\nu^{*3}$ and then \eqref{eq:moments} at $q=6$ gives
\begin{align*}
  \mathbb E_{3,\delta}(P) &\lesssim_{\phi,C_*}\delta^{2+e} \int_{\R^e}\int_{|\xi|\leqslant\delta^{-1}}|\widehat{\mu_\tau}(\xi)|^6\,d\xi\,d\tau\\
  &\lesssim_{\eps,\phi,C_*}\delta^{e+\min\{2s,1\}-\eps} \int_{\R^e}c_s(\mu_\tau)^4\Sigma_{\delta^{-1}}(\mu_\tau)\,d\tau .
\end{align*}
We estimate the Frostman constant uniformly in $\tau$ and use Plancherel to integrate the squared arc masses.

For $0<r\leqslant1$, the first marginal of $\sigma_I$ gives
\begin{equation*}
  \sigma_I(B(x,r))\lesssim\min\{1,r/\delta\}\sim r/(r+\delta)
\end{equation*}
If $\Gamma_I$ meets $B(x,r)$, then every $p\in P_I$ satisfies $|v_p-x_1|\leqslant r+|I|\lesssim r+\delta$. This part of the cylinder is covered by $O_\phi((r+\delta)^{-e})$ balls of radius $r+\delta\in[\delta,2]$. Since $|\widehat g_I(\tau)|\leqslant\|g_I\|_1=\#P_I$,
\begin{align*}
  |\mu_\tau|(B(x,r)) &\lesssim_\phi \frac{r}{r+\delta}
  \sum_{I:\,\Gamma_I\cap B(x,r)\ne\varnothing}\#P_I\\
  &\lesssim_\phi \frac{r}{r+\delta}(r+\delta)^{-e} C\left(\frac{r+\delta}{\delta}\right)^d\leqslant C\delta^{-d}r^s.
\end{align*}
The case $r>1$ follows from $\|\mu_\tau\|\leqslant\#P\lesssim_\phi C\delta^{-d}$. Thus $c_s(\mu_\tau)\lesssim_\phi C\delta^{-d}$ uniformly in $\tau$.

With $I,z$ fixed, the points contributing to $g_I(z)$ lie in $\Gamma_I\times(z-[0,\delta]^e)$, covered by $O_\phi(1)$ balls of radius $\delta$. Hence $\|g_I\|_\infty\lesssim_\phi C\delta^{-e}$. Since the arcs are disjoint, $|\mu_\tau|(\Gamma_I)=|\widehat g_I(\tau)|$. Plancherel now gives
\[
  \int_{\R^e}\Sigma_{\delta^{-1}}(\mu_\tau)\,d\tau =\sum_I\|\widehat g_I\|_2^2 =\sum_I\|g_I\|_2^2 \leqslant\sum_I\|g_I\|_\infty\|g_I\|_1 \lesssim_\phi C\delta^{-e}\#P .
\]

Substitution gives \eqref{eq:discrete}.
\end{proof}

Combining \eqref{eq:discrete} with $\#P\lesssim_\phi C\delta^{-d}$ gives
\[
  \mathbb E_{3,\delta}(P)\lesssim_{\eps,\phi,C_*} C^6\delta^{-\eps}
  \begin{cases}
    \max\{\delta^{-3s},\delta^{1-5s}\},&e=0,\\
    \max\{\delta^{-3d-2},\delta^{1-5d}\},&e=1.
  \end{cases}
\]
When $\phi(v)=v^2$ on $[0,1]$, these are the bounds conjectured by Demeter \cite[Conjecture~1.3 and~(9)]{Dem} for the parabola with $0<s\leqslant1$ and the parabolic cylinder with $1<d\leqslant2$, respectively.

We retain the factor $\#P$ in \eqref{eq:discrete} when $n\geqslant3$. The $\delta$-separated sets in \cite[Corollary~1.6]{OPP} satisfy $\#(P\cap B(x,r))\lesssim r^s\#P$ for $r\geqslant\delta$, so we may take $e=0$, $C\sim\delta^s\#P$ and $C_*=1$. Fixing the last $n-3$ pairs leaves
\[
  \Big|\sum_{j=1}^3(p_j-q_j)-\sum_{j=4}^n(q_j-p_j)\Big|\leqslant\delta.
\]
Since \eqref{eq:positive} is uniform in the translation, so is the bound in \eqref{eq:discrete}. Summing over the $(\#P)^{2n-6}$ choices gives
\[
  \#\Big\{(p_j,q_j)_{j=1}^n\in(P^2)^n:
  \Big|\sum_{j=1}^n(p_j-q_j)\Big|\leqslant\delta\Big\}
  \lesssim_\eps \delta^{\min\{3s,1+s\}-\eps}(\#P)^{2n}.
\]
For $0\leqslant t<\min\{3s,1+s\}$, taking $0<\eps<\min\{3s,1+s\}-t$ gives $n(s,t)=3$ in that corollary for all sufficiently small $\delta$.

\textbf{AI assistance.} The authors acknowledge the use of OpenAI tools in the preparation of this manuscript, including language editing, \LaTeX{} formatting, organization, and assistance with mathematical derivations and proof checks. The authors take full responsibility for all mathematical statements and proofs and for the final manuscript.

\end{document}